\documentclass{amsart}

\usepackage{amssymb,amsfonts,amscd,tikz,enumerate,mathtools,tikz-cd,amsmath}
\usepackage[utf8]{inputenc}
\usepackage[colorlinks,linktocpage]{hyperref}
\hypersetup{linkcolor=[rgb]{0,0,0.715}}
\hypersetup{citecolor=[rgb]{0,0.715,0}}
\usepackage[T1]{fontenc}
\usepackage{esint}

\newtheorem{theorem}{Theorem}[section]
\newtheorem{corollary}[theorem]{Corollary}

\newtheorem{lemma}[theorem]{Lemma}

\newtheorem*{thm1}{Theorem A}
\newtheorem*{thm2}{Theorem B}

\theoremstyle{definition}
\newtheorem{defn}[theorem]{Definition}

\theoremstyle{remark}

\renewcommand{\subset}{\subseteq}

\makeatletter
\let\c@equation\c@theorem
\makeatother
\numberwithin{equation}{section}

\makeatletter
\renewcommand{\l@section}{%
  \@tocline{1}{4pt}{0pt}{}{\bfseries}}
\renewcommand{\l@subsection}{%
  \@tocline{2}{0pt}{1.5em}{}{}}
\makeatother

\title[]{Topology of Gromov-Hausdorff limits of universal covers}
\author{Jikang Wang}
\address{Institute of Geometry and Physics, University of Science and Technology of China, Hefei, Anhui, China, 230026}

\email{wangjikang@ustc.edu.cn}

\begin{document}
\date{}

\begin{abstract}
Let $(M_i,p_i)$ be a sequence of complete Riemannian $n$-manifolds with $\mathrm{Ric}_{M_i}\ge -(n-1)$ and $\mathrm{diam}(M_i)\le D$. Suppose that their universal covers $(\widetilde M_i,\tilde p_i)$ converge to $(Y,\tilde p)$ in the Gromov--Hausdorff sense. We prove that $Y$ is simply connected, confirming a conjecture of Zamora. If, in addition, $\mathrm{sec}_{M_i}\ge -1$ and $\mathrm{Vol}(B_1(\tilde p_i))\ge v$ for some $v>0$, then $\widetilde M_i$ is homeomorphic to $Y$ for all sufficiently large $i$.
\end{abstract}
\maketitle
\tableofcontents
\section{Introduction}
We study the topology of Gromov--Hausdorff limits of universal covers. Let $(M_i,p_i)$ be a sequence of complete Riemannian $n$-manifolds with $\mathrm{Ric}_{M_i}\ge -(n-1)$. By Gromov's precompactness theorem, a subsequence converges in the Gromov--Hausdorff sense to a Ricci limit space $(X,p)$.

The limit space $X$ is semi-locally simply connected \cite{Wang2021}; see also \cite{PanWei2019,Wang2022}. If all $M_i$ are simply connected and have a uniformly bounded diameter, then $X$ is also simply connected. When $X$ is noncompact, however, $X$ may not be simply connected even though $M_i$ are simply connected.

For universal covers, Zamora proved that if $\mathrm{diam}(M_i)\to 0$, then the Gromov--Hausdorff limit $(Y,\tilde{p})$ of $(\widetilde M_i,\tilde p_i)$ is simply connected \cite{Zamora2020}. In the case $\mathrm{diam}(M_i)<D$, Zamora conjectured that the limit of universal covers is simply connected. A partial result from \cite{Wang2023} confirms that $Y/T$ is simply connected where $T$ is the maximal torus of the limit group. Our first theorem confirms Zamora's conjecture.
\begin{thm1}
Let $(M_i,p_i)$ be a sequence of complete Riemannian $n$-manifolds with $\mathrm{Ric}_{M_i}\ge -(n-1)$ and $\mathrm{diam}(M_i)\le D$ for some fixed $D>0$. Let $(\widetilde M_i,\tilde p_i)$
be the universal cover of $(M_i,p_i)$ and let $G_i'$ be its deck transformation group. Suppose that
\[
(\widetilde M_i,\tilde p_i,G_i') \xrightarrow{\mathrm{eGH}} (Y,\tilde p,G).
\]
Then $Y$ is simply connected.
\end{thm1}

We next consider a sequence $(M_i,p_i)$ with $\mathrm{sec}_{M_i}\ge -1$ that converges in the Gromov--Hausdorff sense to $(X,p)$. Suppose that the sequence is noncollapsing, that is, $\mathrm{Vol}(B_1(p_i))\ge v$ for some $v>0$. Then Perelman's stability theorem applies; see Theorem \ref{thm:stability}. If $X$ is compact, then for all sufficiently large $i$ there is a homeomorphism from $M_i$ to $X$ that is an $\epsilon_i$-Gromov--Hausdorff approximation. If $X$ is noncompact, for any $r>0$ and sufficiently large $i$, there are homeomorphisms from $B_r(p_i)$ to $B_r(p)$. 

When $M_i$ have uniformly bounded diameter and the universal covers are noncollapsing, our second theorem gives a global homeomorphism from $\widetilde M_i$ to the limit $Y$ of the universal covers for all sufficiently large $i$.

\begin{thm2}
Assume that $(M_i,p_i)$ is a sequence of complete Riemannian $n$-manifolds satisfying $\mathrm{sec} \ge -1$ and $\mathrm{diam}(M_i) \le D$ for some fixed $D>0$. Let $(\widetilde M_i,\tilde p_i)$ be the universal cover of $(M_i,p_i)$ and let $G_i$ be its deck transformation group. Suppose that $\mathrm{Vol}(B_1(\tilde p_i))\ge v>0$ and that the following convergences hold.
\[
\begin{CD}
(\widetilde{M}_i,\tilde{p}_i,G_i) @>{\mathrm{eGH}}>> (Y,\tilde{p},G)\\
@V{\pi}VV @VV{\pi}V\\
\left(M_i,p_i\right)@>{\mathrm{GH}}>>(X,p).
\end{CD}
\]
Then $\widetilde M_i$ is homeomorphic to $Y$ for all sufficiently large $i$.
\end{thm2}

Theorem B implies a finiteness result.
\begin{corollary}
For every $n\in\mathbb N$ and $D,v>0$, there are at most $C(n,D,v)$ homeomorphism types among the universal covers $\widetilde M$ of complete Riemannian $n$-manifolds $M$ satisfying $\mathrm{sec}_M\ge -1$, $\mathrm{diam}(M)\le D$, and $\mathrm{Vol}(B_1(\tilde p))\ge v$ for some $\tilde p\in\widetilde M$.
\end{corollary}

For aspherical manifolds, Gromov's volume estimate (Theorem~\ref{thm:non-collapsing}) supplies the noncollapsing hypothesis in Theorem~B. We therefore obtain the following corollary, which confirms Rong's conjecture \cite[Conjecture~0.13]{Rong2026}.

\begin{corollary}\label{cor:contratible}
Assume that $(M_i,p_i)$ is a sequence of complete aspherical Riemannian $n$-manifolds satisfying $\mathrm{sec} \ge -1$ and $\mathrm{diam}(M_i) \le D$ for some fixed $D>0$. Let $(\widetilde M_i,\tilde p_i)$ be the universal cover of $(M_i,p_i)$ and let $G_i$ be its deck transformation group. Assume
\[
\begin{CD}
(\widetilde{M}_i,\tilde{p}_i,G_i) @>{\mathrm{eGH}}>> (Y,\tilde{p},G)\\
@V{\pi}VV @VV{\pi}V\\
\left(M_i,p_i\right)@>{\mathrm{GH}}>>(X,p).
\end{CD}
\]
Then $Y$ is a contractible manifold.
\end{corollary}

Corollary~\ref{cor:contratible} and Perelman's stability theorem also give a uniform contractibility estimate for the universal covers of closed aspherical manifolds.
\begin{corollary}
For every $n\in\mathbb N$ and $D,R>0$, there exists $S=S(n,D,R)<\infty$ such that, for every closed aspherical $n$-manifold $M$ with $\sec_M\ge-1$ and $\operatorname{diam}(M)\le D$, and every $ \tilde p \in \widetilde M$, the inclusion
\[
\overline B_R(\tilde p)\hookrightarrow B_S(\tilde p)
\]
is null-homotopic.
\end{corollary}

We outline the proofs of Theorems A and B. Following the approach of \cite{Wang2023}, we study the global topology by constructing compatible actions of the same group on the approximating space and the limit space for each sufficiently large $i$. See also \cite{HHWZ,Wang2024,Wang2026}. In the setting of Theorem A, the group maps in the equivariant approximations give a discrete approximation of $G$ by $G_i'$. Let $H_i\le G_i'$ be the maximal small subgroup, so that $H_i$ converges to $\{e_G\}$. The elements of $G_i'(\tilde p_i,3D)$ normalize $H_i$ (see Section~\ref{subsection:local group}). Since they generate $G_i'$, it follows that $H_i$ is normal in $G_i'$. Under the noncollapsing hypothesis of Theorem~B, $H_i$ is trivial for all sufficiently large $i$. Let $\hat M_i=\widetilde M_i/H_i$, $G_i=G_i'/H_i$ and $\hat p_i$ be the image of $\tilde p_i$ in $\hat M_i$. Then we have
\[
\begin{CD}
(\hat{M}_i,\hat{p}_i,G_i) @>{\mathrm{eGH}}>> (Y,\tilde{p},G)\\
@V{\pi}VV @VV{\pi}V\\
\left(M_i,p_i\right)@>{\mathrm{GH}}>>(X,p).
\end{CD}
\]
Choose an $\epsilon_i$-eGHA $(f_i,\phi_i,\psi_i)$ from $(\hat M_i,\hat p_i,G_i)$ to $(Y,\tilde p,G)$.

\begin{theorem}\label{thm:G_i-actions}(see Theorem \ref{thm:main})
For all sufficiently large $i$, there exist a space $(Y_i,p_i')$, a basepoint-preserving homeomorphism $J_i:(Y_i,p_i')\to(Y,\tilde p)$, and an action of $G_i$ on $Y_i$ by homeomorphisms. Equip $Y_i$ with the pullback metric $J_i^*d_Y$.
Then
\[
(J_i^{-1}\circ f_i,\mathrm{Id},\mathrm{Id}): (\hat M_i,\hat p_i,G_i)\longrightarrow(Y_i,p_i',G_i)
\]
is an $\epsilon_i$-eGHA.
\end{theorem} 
When $G$ has finitely many connected components, a similar construction appears in \cite[Section~5]{Wang2026} in the setting of local singular fibrations. The main additional difficulty here is that $G/G_0$ may be infinite.

The action of $G_i$ on $\hat M_i$ is isometric. Its action on $Y_i$
need not be isometric, but for each fixed $R>0$, every
$g\in G_i(p_i',R)$ distorts distances between points of $B_R(p_i')$
by at most $\epsilon_i$.

The proof uses the following form of Abels’s global slice theorem \cite{Abels1974}.
\begin{theorem}\label{thm:global slice}
Assume that $X$ is a locally compact connected metric space and $G$ is a closed subgroup of $\mathrm{Isom}(X)$. Suppose that $G$ is a connected Lie group and $K \le G$ is a maximal compact subgroup. Then there exists a global $K$-slice $S \subset X$. 
\end{theorem}
A global $K$-slice $S$ is a $K$-invariant subset such that $X$ is $G$-equivariantly homeomorphic to $G \times_K S$. $G \times_K S:=(G \times S)/ \sim$ where $(gh,x) \sim (g,hx)$ for any $g \in G$, $h \in K$ and $x \in S$.

We sketch the proof of Theorem~\ref{thm:G_i-actions}. Let $G_0$ be the identity component of $G$. For all sufficiently large $i$, there is a normal subgroup $\Gamma_i\triangleleft G_i$ such that $\Gamma_i$ converges to $G_0$ and $G_i/\Gamma_i\cong G/G_0$ (see Section~\ref{subsec:universal covers}). The identity component $G_0$ is nilpotent, so its maximal torus $T$ is a maximal compact subgroup. Abels's theorem therefore gives a global $T$-slice $S\subset Y$ and a $G_0$-equivariant homeomorphism $Y\cong G_0\times_T S$.

We embed $\Gamma_i$ in a connected nilpotent Lie group $N_i$ and construct a Lie group $E_i$ containing both $N_i$ and $G_i$. A diffeomorphism $\varphi_i:N_i\to G_0$ identifies the maximal
torus $T_i$ of $N_i$ with $T$ and satisfies $\varphi_i(gh)=\varphi_i(g)\varphi_i(h)$ for
$g\in N_i$ and $h\in T_i$. Hence $[g,s]\mapsto[\varphi_i(g),s]$
defines a homeomorphism
\[
Y_i:=N_i\times_{T_i}S \longrightarrow G_0\times_T S\cong Y.
\]
The subgroup $\Gamma_i$ acts on $Y_i$ by left translation on the first factor. To extend this action to $G_i$, we use the action of $G$ on $Y$ to construct maps on $Y_i$ corresponding to representatives of $G_i/\Gamma_i$. These maps initially satisfy the multiplication relations only up to an error in the $N_i$-coordinate. An averaging argument corrects this error and yields an action of $G_i$ on $Y_i$ by homeomorphisms.

{\bf Acknowledgments.}
We thank Xiaochun Rong for helpful discussions. 

\section{Preliminaries}
\subsection{Equivariant Gromov--Hausdorff convergence}

We recall the notion of equivariant Gromov--Hausdorff convergence introduced by Fukaya and Yamaguchi \cite{Fukaya1986,FukayaYamaguchi1992}.

Let $(X,p)$ and $(Y,q)$ be metric spaces, and let $H\le\mathrm{Homeo}(X)$ and $K\le\mathrm{Homeo}(Y)$ be closed subgroups. For $r>0$, define
\[
H(p,r)=\{h\in H:d_X(hp,p)\le r\},
\qquad
K(q,r)=\{k\in K:d_Y(kq,q)\le r\}.
\]

For any $\epsilon>0$, an $\epsilon$-equivariant Gromov–Hausdorff approximation (abbreviated $\epsilon$-eGHA) is a triple of maps $(f,\phi,\psi)$,
\[
f:B_{1/\epsilon}(p)\to B_{1/\epsilon}(q), \ \phi:H(p,1/\epsilon)\to K(q,1/\epsilon), \ \psi:K(q,1/\epsilon)\to H(p,1/\epsilon),
\]
satisfying the following conditions:
\begin{enumerate}
\item $f(p)=q$, $\phi(e_H)=e_K$, and $\psi(e_K)=e_H$.

\item
The image of $f$ is $2\epsilon$-dense in $B_{1/\epsilon}(q)$. For all $x_1,x_2\in B_{1/\epsilon}(p)$, we have $\left| d_Y(f(x_1),f(x_2))-d_X(x_1,x_2) \right| \le\epsilon$.

\item
For every $h\in H(p,1/\epsilon)$ and every $x$ such that
$x,hx\in B_{1/\epsilon}(p)$,
\[
d_Y\bigl(\phi(h)f(x),f(hx)\bigr)<\epsilon.
\]

\item
For every $k\in K(q,1/\epsilon)$ and every $x$ such that
$x,\psi(k)x\in B_{1/\epsilon}(p)$,
\[
d_Y\bigl(kf(x),f(\psi(k)x)\bigr)<\epsilon.
\]
\end{enumerate}

The equivariant Gromov--Hausdorff distance $d_{\mathrm{eGH}}\bigl((X,p,H),(Y,q,K)\bigr)$ is the infimum of all $\epsilon>0$ for which such an $\epsilon$-eGHA exists. We say that $(X_i,p_i,G_i)$ converges to $(X,p,G)$ in the equivariant Gromov--Hausdorff sense if
\[
d_{\mathrm{eGH}}\bigl((X_i,p_i,G_i),(X,p,G)\bigr) \le \epsilon_i \to 0.
\]

We use $\epsilon_i$ for any positive sequence tending to zero. The sequence may depend on parameters held fixed in the argument, and we may enlarge it without changing notation.

When we write $f:B_r(x)\to B_r(y)$ for an $\epsilon$-GHA, we allow either ball to omit points within $\epsilon$ of its boundary. We use the same convention when $f$ is a homeomorphism.

We will use the following equivariant precompactness theorem.
\begin{theorem}[\cite{Fukaya1986,FukayaYamaguchi1992}]
\label{def:eGH}
Let $(X_i,p_i)$ be a sequence of proper metric spaces converging to a proper metric space $(X,p)$ in the Gromov--Hausdorff sense. For each $i$, let $G_i\le\mathrm{Isom}(X_i)$ be a closed subgroup. Then, after passing to a subsequence,
\[
(X_i,p_i,G_i)\xrightarrow{\mathrm{eGH}}(X,p,G),
\]
where $G\le\mathrm{Isom}(X)$ is a closed subgroup. Moreover,
\[
(X_i/G_i,\bar p_i)\xrightarrow{\mathrm{GH}}(X/G,\bar p),
\]
where $\bar p_i$ and $\bar p$ denote the images of $p_i$ and $p$ in the respective quotient spaces.
\end{theorem}

We also use the following convergence result for quotient actions.
\begin{lemma}[\cite{Wang2023}]
\label{lem:quotient_eGH}
Let $(X_i,p_i)$ be proper geodesic metric spaces, and let $G_i\le\mathrm{Isom}(X_i)$ be closed subgroups. Suppose that $G_i'\trianglelefteq G_i$ is a closed normal subgroup for each $i$ and that
\[
(X_i,p_i,G_i,G_i')
\xrightarrow{\mathrm{eGH}}
(X,p,G,G').
\]
Then $G'$ is a normal subgroup of $G$, and the induced quotient actions converge:
\[
\begin{CD}
(X_i,p_i,G_i,G_i')
@>{\mathrm{eGH}}>>
(X,p,G,G')\\
@V{\pi}VV @VV{\pi}V\\
(X_i/G_i',\bar p_i,G_i/G_i')
@>{\mathrm{eGH}}>>
(X/G',\bar p,G/G').
\end{CD}
\]
\end{lemma}

In Lemma~\ref{lem:quotient_eGH}, the actions of $G_i/G_i'$ on $X_i/G_i'$ and of $G/G'$ on $X/G'$ need not be effective. The induced quotient group maps are almost homomorphic on large domains. Passing to the images of the quotient groups in the respective isometry groups gives the corresponding convergence of effective actions.

\begin{lemma}\label{lem:eGH discrete appro}
Let $(X_i,p_i)$ and $(X,p)$ be proper metric spaces. Let $\Gamma_i\le\mathrm{Isom}(X_i)$ be discrete subgroups, and let $\Gamma\le\mathrm{Isom}(X)$ be a closed subgroup. Suppose that
\[
(X_i,p_i,\Gamma_i)
\xrightarrow{\mathrm{eGH}}
(X,p,\Gamma)
\]
and that $\Gamma$ is a Lie group. Then the local group maps $\varphi_i:\Gamma_i \to \Gamma$ associated with the eGHA form a discrete approximation of $\Gamma$ in the sense of Definition~\ref{defn:discrete appoximation}.
\end{lemma}

We specify our convention for metrics on groups. Suppose that
\[
(X_i,p_i,G_i)\xrightarrow{\mathrm{eGH}}(X,p,G).
\]
For $\epsilon>0$, we say that $g,h\in G_i(p_i,1/(10\epsilon))$ act $\epsilon$-close to one another if
\[
d_i(g^{-1}hx,x)<\epsilon
\qquad
\text{for every }x\in B_{1/\epsilon}(p_i).
\]

On the limit group $G$, fix a compatible left-invariant metric $d_G$. For each $i$, let $d_{G_i}$ be a left-invariant metric on $G_i$. Fix a large $R$ and assume that for all sequences $g_i,h_i\in G_i(p_i,R)$ converging to $g,h\in G(p,R)$, we have $d_{G_i}(g_i,h_i)\to d_G(g,h)$. Then there is a function $\Phi(\epsilon)\to0$ as $\epsilon\to0$ such that, for all sufficiently large $i$, the inequality $d_{G_i}(g_i,h_i)<\epsilon$ for $g_i,h_i\in G_i(p_i,R)$ implies that $g_i$ and $h_i$ act $\Phi(\epsilon)$-close in the preceding sense. Once these metrics have been fixed, we call $g_i$ and $h_i$ $\epsilon$-close if $d_{G_i}(g_i,h_i)<\epsilon$. 

\subsection{Topological results under lower curvature bounds}
Colding and Naber proved that the isometry group of every Ricci limit space is a Lie group \cite{CheegerColding2000a,ColdingNaber2012}. The following theorem extends this conclusion to the $\mathrm{RCD}(K,N)$ setting.
\begin{theorem}[\cite{GuSan2019,Sosa2018}]\label{theorem:Lie}
The isometry group of any $\mathrm{RCD}(K,N)$ space is a Lie group.
\end{theorem}

We recall the generalized Margulis lemma of Kapovitch and Wilking \cite{KapovitchWilking2011}; see also \cite{DSZZ2023} for the RCD setting.
\begin{theorem}\label{KW}
There are constants $C=C(n)>0$ and $\epsilon=\epsilon(n)>0$ with the following property. Let $(M,p)$ be a complete Riemannian $n$-manifold with $\mathrm{Ric}\geq -(n-1)$. Then the image of the inclusion-induced homomorphism
\[
\pi_1(B_\epsilon(p),p)\longrightarrow\pi_1(M,p)
\]
contains a normal nilpotent subgroup of index at most $C$. This subgroup admits a nilpotent basis of length at most $n$.
\end{theorem}

Mondino and Wei proved that every $\mathrm{RCD}(K,N)$ space $(X,d,\mathfrak m)$ admits a universal cover $\widetilde X$. Equipped with the lifted metric and measure, $\widetilde X$ is again an $\mathrm{RCD}(K,N)$ space \cite{MondinoWei2019}. $\mathrm{RCD}(K,N)$ spaces are semi-locally simply connected \cite{Wang2022}. See also \cite{PanWei2019,Wang2021} for Ricci limit spaces. Consequently, $\pi_1(X,p)$ is naturally isomorphic to the group of deck transformations of $\widetilde X\to X$.

We also use Gromov’s volume lower bound for universal covers of compact aspherical manifolds \cite{Gromov1983}; see also \cite{BrueNaberSemola2024}.
\begin{theorem}\label{thm:non-collapsing}
Assume that $M$ is a compact aspherical $n$-manifold with $\mathrm{Ric} \ge -(n-1)$ and $\mathrm{diam}(M) \le D$. Then there is a constant $v(n,D)>0$ such that $\mathrm{Vol}(B_1(\tilde p))\geq v(n,D)$ for every $\tilde p\in\widetilde M$. 
\end{theorem} 

We next state Perelman’s stability theorem \cite{Perelman1991}; see also \cite{Kapovitch2007}.
\begin{theorem}\label{thm:stability}
For a sequence of $n$-dimensional geodesic $\mathrm{Alex}(-1)$ spaces $(X_i,p_i)$, suppose that $(X_i,p_i) \overset{GH}\to (Y,p)$ and $\mathcal{H}^n(B_1(p_i)) \ge v > 0$. For each fixed $r>0$ and all sufficiently large $i$, dropping some points $\epsilon_i$-close to the boundary if necessary, there is a homeomorphism $f_i:B_r(p_i)\to B_r(p)$ that is an $\epsilon_i$-GHA.
\end{theorem}
\subsection{Covering spaces and defining subsets}\label{subsec:universal covers}
Suppose that $G$ is a group. A local group $S\subset G$ is a subset containing the identity. We usually take $S$ to be symmetric. Let $F$ be the free group on the symbols $e_g$ for $g\in S$. Define $\hat S$ to be the quotient of $F$ by the normal subgroup generated by 
\[
e_{g_1}e_{g_2}e_{g_1g_2}^{-1},
\qquad g_1,g_2,g_1g_2\in S.
\]
We call $\hat S$ the groupification of $S$.

The map
\[
\iota:S\longrightarrow\hat S,\qquad \iota(g)=[e_g],
\]
is a local group homomorphism, i.e., it preserves every product defined within $S$. There is also a
canonical homomorphism
\[
\pi:\hat S\longrightarrow G,\qquad \pi([e_g])=g.
\]
Since $\pi\circ\iota$ is the inclusion of $S$ into $G$, the map
$\iota$ is injective. Moreover, every local homomorphism
$\phi:S\to H$ to a group $H$ extends uniquely to a homomorphism
$\hat\phi:\hat S\to H$ satisfying $\hat\phi\circ\iota=\phi$.

If $S$ generates $G$, then $\pi$ is surjective. We say that $S$
defines $G$ if $\pi$ is an isomorphism. Thus the elements
of $S$ generate $G$, and the product relations visible within $S$
generate all relations among them.

For a cocompact isometric action on a simply connected $\mathrm{RCD}(K,N)$ space, the following lemma gives a defining set in terms of displacement \cite{FukayaYamaguchi1992,SantosZamora,Wang2023}.
\begin{lemma}\label{lemma:simply}
Let $(X,p,d,\mathfrak m)$ be a simply connected $\mathrm{RCD}(K,N)$ space and let $G$ be a closed subgroup of $\mathrm{Isom}(X)$. If $\mathrm{diam}(X/G)\leq D$ for some $D>0$, then $G(p,20D)$ defines $G$.
\end{lemma}

We will use the following consequence of the proof of \cite[Theorem~3.4]{Wang2023}; see also \cite[Theorem 3.10]{FukayaYamaguchi1992}.
\begin{theorem}\label{theorem:conv to G_0}
Let $(X_i,p_i)$ be proper geodesic metric spaces, and let $G_i\le\mathrm{Isom}(X_i)$ be closed subgroups. Suppose that
\[
(X_i,p_i,G_i)\xrightarrow{\mathrm{eGH}}(X,p,G),
\]
where $G$ is a Lie group with identity component $G_0$.
Assume that there exists $R>0$ such that $G$ is generated by $G(p,R/2)$ and the set $G_i(p_i,R)$ defines $G_i$ for all sufficiently large $i$. Then there are closed normal subgroups
$\Gamma_i\trianglelefteq G_i$ such that
\[
(X_i,p_i,G_i,\Gamma_i)
\xrightarrow{\mathrm{eGH}}(X,p,G,G_0).
\]
For all sufficiently large $i$, we have $G_i/\Gamma_i\cong G/G_0$, and $\Gamma_i$ is generated by elements that are $\epsilon_i$-close to the identity.
\end{theorem}

The next lemma describes when a defining set descends to a quotient; see \cite[Lemma~2.10]{Wang2023}.
\begin{lemma}\label{lemma:defining_quotient} 
Let $S$ be a defining subset of a group $G$, and let $H\trianglelefteq G$ be a normal subgroup. If $S\cap H$ generates $H$, then $\pi(S)$ defines $G/H$, where $\pi:G\to G/H$ is the quotient homomorphism.
\end{lemma}
By Lemma \ref{lemma:defining_quotient}, the quotient group $G_i/\Gamma_i\cong G/G_0$ in Theorem \ref{theorem:conv to G_0} is finitely presented; see also \cite[Theorem 4.2]{FukayaYamaguchi1994}.

\subsection{Local groups and discrete approximations}\label{subsection:local group}
We use results of Breuillard, Green, and Tao \cite{BGT} and of Zamora \cite{Zamora2020} on discrete local groups; see also \cite{SantosZamora}.

\begin{defn}\label{defn:discrete appoximation}
Let $\Gamma$ be a Lie group equipped with a proper compatible left-invariant metric $d_\Gamma$, and let $(\Gamma_i)$ be a sequence of discrete local groups. Maps $\varphi_i:\Gamma_i\to\Gamma$, with $\varphi_i(e_i)=e_\Gamma$, form a discrete approximation of $\Gamma$ if there exist sequences $R_i\to\infty$ and $\epsilon_i\to0$ such that, for all sufficiently large $i$, the following conditions hold with $U_i:=\varphi_i^{-1}(B_{R_i}(e_\Gamma))$.
\begin{enumerate}
\item
$U_i$ is a finite multiplicative set.

\item
$\varphi_i(U_i)$ is $\epsilon_i$-dense in
$B_{R_i}(e_\Gamma)$.

\item
For every $g_1,g_2\in U_i$, the product $g_1g_2^{-1}$
is well-defined, and
\[
d_\Gamma\bigl(
\varphi_i(g_1g_2^{-1}),
\varphi_i(g_1)\varphi_i(g_2)^{-1}
\bigr)\le\epsilon_i.
\]
\end{enumerate}
\end{defn}

Only the local structure on $U_i$ is relevant to our arguments. We may assume that $\Gamma_i=U_i^{200}$.

\begin{defn}\label{defn:small subgroups}
Let $\varphi_i:\Gamma_i\to\Gamma$ form a discrete approximation.
A sequence of genuine subgroups $H_i\le\Gamma_i$ with $H_i\subset U_i$ is called
small with respect to $\varphi_i$ if there exists
a sequence $\epsilon_i\to0$ such that $\varphi_i(H_i)\subset B_{\epsilon_i}(e_\Gamma)$.
We say that $(\Gamma_i)$ has no small subgroups with
respect to $\varphi_i$ if every such sequence $(H_i)$
is eventually trivial.
\end{defn}

By \cite[Proposition~7.3]{BGT} and the escape norm estimate in \cite{BGT}, for all large $i$, the discrete approximation $\Gamma_i$ has a maximal small subgroup $H_i$.
Since $\varphi_i$ is almost homomorphic on $U_i$, $H_i$ is normalized by $U_i$. By our convention that $\Gamma_i=U_i^{200}$, $H_i$ is normal in $\Gamma_i$ and
$\bar\varphi_i:\Gamma_i/H_i\longrightarrow\Gamma$
is a discrete approximation with no small subgroups.

We next recall the structure of discrete approximate groups.
Let $G$ be a discrete local group. For elements $u_1,\dots,u_k\in G$
and parameters $C_1,\dots,C_k>0$ for which all the products below are well-defined, set
\[
P(u_1,\dots,u_k;C_1,\dots,C_k)
:=
\left\{
u_1^{n_1}\cdots u_k^{n_k}:
n_j\in\mathbb{Z},\ |n_j|\le C_j
\text{ for }1\le j\le k
\right\}.
\]
The nilprogressions appearing below satisfy additional
triangular commutator relations.

\begin{theorem}[\cite{BGT,Zamora2020}]
\label{thm:nil}
Let $\Gamma$ be a $k$-dimensional Lie group equipped with
a left-invariant metric, and let
$\varphi_i:\Gamma_i\to\Gamma$ be a discrete approximation
by discrete local groups. Let $H_i$ be the small subgroups
constructed above, and let $\bar\varphi_i:\Gamma_i/H_i\longrightarrow\Gamma$
denote the corresponding quotient approximations.

Then there exist constants $C,\delta>0$ such that, for all
sufficiently large $i$, there are elements
$u_{i,1},\dots,u_{i,k}\in\Gamma_i/H_i$ and parameters
$C_{i,1},\dots,C_{i,k}>0$ for which the nilprogression
\[
P_i=P(u_{i,1},\dots,u_{i,k};C_{i,1},\dots,C_{i,k})
\]
is well-defined and has the following properties:
\begin{enumerate}
\item
For every $1\le j\le k$, $C_{i,j}\longrightarrow\infty$ as $i\to\infty$.

\item
For every $1\le l<j\le k$,
\[
[u_{i,l},u_{i,j}]
\in
P\left(
u_{i,j+1},\dots,u_{i,k};
\frac{C C_{i,j+1}}{C_{i,l}C_{i,j}},
\dots,
\frac{C C_{i,k}}{C_{i,l}C_{i,j}}
\right).
\]

\item
We have $\bar\varphi_i^{-1}(B_\delta(e_\Gamma))\subset P_i$ and $\bar\varphi_i(P_i)\subset B_C(e_\Gamma)$.

\item
The ordered representation is unique in these ranges. If integers
$n_j,n_j'$ satisfy $|n_j|,|n_j'|\le C_{i,j}$ for every $j$ and
$u_{i,1}^{n_1}\cdots u_{i,k}^{n_k}=u_{i,1}^{n_1'}\cdots u_{i,k}^{n_k'}$,
then $n_j=n_j'$ for every $1\le j\le k$.
\end{enumerate}
\end{theorem}

In \cite{Zamora2020}, the uniqueness assertion in Theorem~\ref{thm:nil} holds only on a subset of the nilprogression, called its grid part. To simplify the notation, we use the grid parts of these nilprogressions and use the notation $P_i$. For all sufficiently large $i$, the groupification of $P_i$ is a finitely generated torsion-free nilpotent group of rank $k$, embedded as a lattice in a $k$-dimensional connected, simply connected nilpotent Lie group $N_i$; see \cite[Theorem~2.53]{Zamora2020}.

To compare the Lie algebras of $N_i$ and $\Gamma$, we recall the definition of a strong Malcev basis and the coordinates it determines.

\begin{defn}
Let $\mathfrak{n}$ be a nilpotent Lie algebra.
An ordered basis $(v_1,\dots,v_k)$ of $\mathfrak{n}$ is
called a strong Malcev basis if, for every
$1\le j\le k$, the subspace
\[
V_j:=\operatorname{span}\{v_{j+1},\dots,v_k\}
\]
is an ideal of $\mathfrak{n}$ and $v_j+V_j$ lies in the
center of $\mathfrak{n}/V_j$. Here $V_k=\{0\}$.
\end{defn}

\begin{theorem}\label{thm:nil str}
Let $N$ be a $k$-dimensional connected, simply connected
nilpotent Lie group, and let $\mathfrak{n}$ be its Lie
algebra. Suppose that $(v_1,\dots,v_k)$ is a strong Malcev
basis of $\mathfrak{n}$. Then:
\begin{enumerate}
\item
The exponential map $\exp_N:\mathfrak{n}\longrightarrow N$ is a diffeomorphism.

\item
The map $\psi:\mathbb{R}^k\longrightarrow N$, $\psi(x_1,\dots,x_k)=\exp_N(x_1v_1)\cdots\exp_N(x_kv_k)$, is a diffeomorphism.

\item
After identifying $\mathfrak{n}$ with $\mathbb{R}^k$
through the given basis, the mutually inverse maps
$\exp_N^{-1}\circ\psi:\mathbb{R}^k\longrightarrow\mathbb{R}^k$ and $\psi^{-1}\circ\exp_N:\mathbb{R}^k\longrightarrow\mathbb{R}^k$
are polynomial maps whose degrees are bounded solely in
terms of $k$.
\end{enumerate}
\end{theorem}

Consider the nilprogressions in Theorem~\ref{thm:nil},
\[
P_i=P(u_{i,1},\dots,u_{i,k};C_{i,1},\dots,C_{i,k}).
\]
For each $1\le j\le k$, define
$g_{i,j}:=u_{i,j}^{\lfloor C_{i,j}/C\rfloor}$ and
$v_{i,j}:=\log_{N_i}(g_{i,j})\in\mathfrak n_i$.
Then $(v_{i,1},\dots,v_{i,k})$ is a strong Malcev basis of $\mathfrak n_i$. By the choice of $C_{i,j}$, there is $\epsilon'>0$ such that $\bar\varphi_i(g_{i,j})\notin B_{\epsilon'}(e_\Gamma)$ for every $j$ and all sufficiently large $i$. After passing to a subsequence, we may assume that
$\bar\varphi_i(g_{i,j})\longrightarrow g_j\in\Gamma_0\setminus\{e_\Gamma\}$ for every
$1\le j\le k$, where $\Gamma_0$ is the identity component of $\Gamma$.

Let $\mathfrak g$ be the Lie algebra of $\Gamma_0$. The corresponding limiting one-parameter segments determine vectors $v_j\in\mathfrak g$ with $\exp_\Gamma(v_j)=g_j$. By \cite{BGT,Zamora2020}, $(v_1,\dots,v_k)$ is a strong Malcev basis of $\mathfrak g$.

Let $\widetilde\Gamma_0$ be the universal covering group of $\Gamma_0$. These bases determine ordered exponential charts $\psi_i:\mathbb R^k\to N_i$ and $\psi:\mathbb R^k\to\widetilde\Gamma_0$ as in Theorem~\ref{thm:nil str}. In these coordinates, the multiplication laws are
\[
Q_i(x,y):=\psi_i^{-1}(\psi_i(x)\psi_i(y)),
\qquad
Q(x,y):=\psi^{-1}(\psi(x)\psi(y)).
\]

Using the Baker–Campbell–Hausdorff formula, Zamora proved the following coefficientwise convergence result for the multiplication laws $Q_i$ \cite[Proposition~8.2]{Zamora2020}.
\begin{theorem}\label{thm:Q conv}
For all sufficiently large $i$, the maps $Q_i$ and $Q$ are polynomial maps of degree at most $d(k)$. Moreover, the coefficients of $Q_i$ converge to the corresponding coefficients of $Q$.
\end{theorem}

\section{\texorpdfstring{Construction of $(Y_i,G_i)$}{Construction of (Yi, Gi)}}
In this section, we prove the following theorem which implies Theorem \ref{thm:G_i-actions}.
\begin{theorem}\label{thm:main}
Let $(X_i,p_i,d_i,\mathfrak m_i)$ be a sequence of $\mathrm{RCD}(K,N)$ spaces. Let $G_i$ be a discrete subgroup of the group of measure-preserving isometries of $X_i$, and assume that $\operatorname{diam}(X_i/G_i)\le D$. Suppose that
\[
(X_i,p_i,d_i,\mathfrak m_i,G_i)\xrightarrow{\mathrm{emGH}}(Y,p,d,\mathfrak m,G)
\]
and that $G_i(p_i,R)$ defines $G_i$ for some fixed $R\ge 20D$. Let $(f_i,\phi_i,\psi_i)$ be the corresponding eGHA. Assume that $(G_i)$ has no small subgroups with respect to $\phi_i$.

Then, for all sufficiently large $i$, there exist a topological space $(Y_i,p_i')$, an action of $G_i$ on $Y_i$ by homeomorphisms, and a basepoint-preserving homeomorphism $J_i:(Y_i,p_i')\to(Y,p)$. With the pullback metric $J_i^*d$ on $Y_i$, the map
\[
(J_i^{-1}\circ f_i,\mathrm{Id},\mathrm{Id}):(X_i,p_i,G_i)\longrightarrow(Y_i,p_i',G_i)
\]
is an $\epsilon_i$-eGHA.
\end{theorem}
 
\subsection{\texorpdfstring{Construction of $N_i$ and $E_i$}{Construction of Ni and Ei}}
We use the notation in Theorem \ref{thm:main}. The structure theorem for approximate groups implies that $G_0$ is nilpotent. When the $G_i$-actions are free, this also follows from the Margulis lemma.

By Theorem \ref{theorem:conv to G_0} and Lemma \ref{lemma:defining_quotient}, there exists a normal subgroup $\Gamma_i \triangleleft G_i$ converging to $G_0$ and there is a natural isomorphism $G_i/\Gamma_i\cong G/G_0$.
We first construct a connected nilpotent Lie group $N_i$ and a natural embedding $\Gamma_i\hookrightarrow N_i$. We then construct a group $E_i$ containing both $N_i$ and $G_i$.

Let $T$ be the maximal torus of $G_0$. Write $t_2=\dim T$ and $t_1=\dim(G_0/T)$. Let $\tilde{G}_0$ be the universal cover of $G_0$ and $D_{\infty}:=\ker(\pi: \tilde{G}_0 \to G_0)$. 

Choose $\delta'>0$ so that $B_{2\delta'}(e_G)$ contains no nontrivial subgroup. Since $(\Gamma_i)$ has no small subgroups with respect to $\phi_i$, the structure theorem for approximate groups gives $0<\delta<\delta'/2$ and a nilprogression $P_i\subset\Gamma_i$ such that $\phi_i^{-1}(B_{2\delta}(e_G))\subset P_i$ and $\phi_i(P_i)\subset B_{\delta'}(e_G)$. For large $i$, $P_i$ defines a torsion-free nilpotent group $\tilde{\Gamma}_i$ with rank $t_1+t_2$. Let $\tilde N_i$ be the Malcev completion of $\tilde{\Gamma}_i$. Then there is a natural injective local group homomorphism $\iota_i:P_i \to \tilde{N}_i$. 

Fix a smooth left-invariant Riemannian metric on $G_0$ and equip $\tilde G_0$ with its pullback. We use the following construction from \cite{Wang2024,Wang2026}.
\begin{lemma}\label{lemma:homo}
After passing to a subsequence, there exist left-invariant metrics $g_i$ on $\tilde N_i$ and diffeomorphisms $\tilde\varphi_i:\tilde N_i\to\tilde G_0$ such that $(\tilde\varphi_i^{-1})^*g_i$ converges in $C^\infty$ on compact sets to $\tilde G_0$.
\end{lemma}
\begin{proof}
Let $\{u_{i,1},\dots,u_{i,t_1+t_2}\}$ be the basis of $P_i$. For each $1 \le t \le t_1+t_2$, let $S_{i,t}\in\mathbb N$ be the smallest positive integer such that $\phi_i(u_{i,t}^{S_{i,t}})\notin B_{\delta}(e_{G_0})$. After passing to a subsequence, suppose that $\phi_i(u_{i,t}^{S_{i,t}})\to u_t\in G_0$. Let $\mathfrak{n}_i$ be the Lie algebra of $\tilde{N}_i$ and $\mathfrak{g}$ be the Lie algebra of $\tilde{G}_0$. 

Choose $v_{i,t} \in \mathfrak{n}_i$ and $v_t \in \mathfrak{g}$ so that $\exp_{\tilde N_i}(v_{i,t})=u_{i,t}^{S_{i,t}}$ and $\exp_{G_0}(v_{t})=u_t$. Notice that $\delta'>0$ is small and we choose the unique $v_t$ such that $\exp_{G_0}(sv_{t}) \in B_{\delta'}(e_{G_0})$ for all $s \in [0,1]$. Let $g$ be the metric tensor on $\mathfrak{g}$ and define a left-invariant metric on $\tilde{N}_i$ by
\[
g_i(v_{i,t},v_{i,t'})=g(v_t,v_t'), 
\qquad(1\le t,t'\le t_1+t_2).
\]
We have a linear map from $\mathfrak{n}_i$ to $\mathfrak{g}$, which maps $v_{i,t}$ to $v_t$. This induces a diffeomorphism $\tilde{\varphi}_i:\tilde{N}_i \to \tilde{G}_0$. The conclusion follows from Theorem~\ref{thm:Q conv}. 
\end{proof}

Let $D_i':=\ker(\pi: \tilde{\Gamma}_i \to \Gamma_i)$. Notice that by the proof of Lemma \ref{lemma:homo}, on a large ball of the identity,
\[
\pi \circ \tilde{\varphi}_i: \tilde{\Gamma}_i \to \tilde{G}_0 \to G_0
\]
is $\epsilon_i$-close to 
\[
\phi_i \circ \pi: \tilde{\Gamma}_i \to \Gamma_i \to G_0.
\] 
By Lemma \ref{lem:quotient_eGH} and the construction of $\tilde{\varphi}_i$, $\tilde{\varphi}_i(D_i')$ converges in the pointed sense to $D_{\infty}$. So far $\tilde{\varphi}_i(D_i')$ is only close to $D_{\infty}$ on each fixed ball about the identity. We next slightly modify $\tilde{\varphi}_i$ so that $\tilde{\varphi}_i(D_i')=D_{\infty}$ on each fixed ball about the identity.
\begin{lemma}\label{lemma:D_i}
After a small modification of $\tilde\varphi_i:\tilde N_i\to\tilde G_0$, there exists a central subgroup $D_i\le D_i'$ such that $\tilde{\varphi}_i$ is a local group isomorphism from a large ball in $D_i$ to a large ball in $D_{\infty}$, which induces an isomorphism between $D_i$ and $D_{\infty}$. Moreover, for any $r>0$, if $i$ is large enough, $D_i' \cap B_r(e_{\tilde{N}_i}) = D_i \cap B_r(e_{\tilde{N}_i})$
\end{lemma}
\begin{proof}
Notice that $\iota_i:P_i \to \tilde{N}_i$ is injective and $\phi_i^{-1}(B_{2\delta}(e_G))\subset P_i$. Thus distinct elements of $D_i'$ are at least $\delta$ apart.
Let $\{h_1,\dots,h_{t_2}\}$ be a basis of $D_{\infty}$. For each $1 \le t \le t_2$, choose the unique element $h_{i,t} \in D_i'$ close to $h_t \in D_{\infty}$. Let $D_i=\langle h_{i,1},\ldots,h_{i,t_2}\rangle$.

We first show that $\{h_{i,1},\dots,h_{i,t_2}\}$ are in the center of $\tilde{N}_i$. In fact, for each $1 \le t \le t_1+t_2$ and $1 \le j \le t_2$, since the basis $u_{i,t}$ of $P_i$ is $\epsilon_i$-close to the identity, $[\iota_i(u_{i,t}),h_{i,j}] \in D_i'$ is close to the identity. By the uniform discreteness of $D_i'$, $[\iota_i(u_{i,t}),h_{i,j}]$ is trivial. Since $\{\iota_i(u_{i,t})\}$ is the basis of $\tilde{N}_i$, by Malcev's theorem, $h_{i,j}$ is in the center.

We then prove that $\{h_{i,1},\dots,h_{i,t_2}\}$ are linearly independent. Assume there exist $a_{i,t} \in \mathbb{R}$ so that $\sum_{t=1}^{t_2} a_{i,t}h_{i,t}=e_{\tilde{N}_i}$ and $\sum_{t=1}^{t_2} a_{i,t}^2=1$. Passing to a subsequence if necessary, $a_{i,j}$ converges to $a_j$ so that $\sum_{t=1}^{t_2} a_{t}h_{t}=e_{\tilde{G}_0}$ and $\sum_{t=1}^{t_2} a_{t}^2=1$, a contradiction to that $\{h_1,\dots,h_{t_2}\}$ are linearly independent. 

Fix $r>0$. Suppose that $D_i' \cap B_r(e_{\tilde{N}_i}) \ne D_i \cap B_r(e_{\tilde{N}_i})$ for infinitely many $i$. Passing to a subsequence, choose $g_i\in(D_i'\setminus D_i)\cap B_r(e_{\tilde N_i})$ and assume $g_i \to g \in D_{\infty}$. Since $\{h_1,\dots,h_{t_2}\}$ is a basis of $D_{\infty}$, there exist $a_t \in \mathbb{Z}$ so that $g=\sum_{t=1}^{t_2} a_th_t$. Then for large $i$, $g_i$ is $\epsilon_i$ close to $\sum_{t=1}^{t_2} a_th_{i,t}$. By the uniform discreteness, $g_i = \sum_{t=1}^{t_2} a_th_{i,t} \in D_i$, a contradiction.

Notice that $\tilde \varphi_i:\tilde{N}_i \to \tilde{G}_0$ is constructed by a linear map on Lie algebras. We now slightly modify the linear map. Let $v'_{i,t} \in \mathfrak{n}_i$ and $v'_{t} \in \mathfrak{g}$ be the Lie algebra of $h_{i,t}$ and $h_t$ respectively, $1 \le t \le t_2$. $\{ v'_{1}, \dots, v'_{t_2}\}$ are linearly independent vectors in the center. With the notation of Lemma \ref{lemma:homo}, choose $1\le j_1<\cdots<j_{t_1}\le t_1+t_2$ so that $v_{j_1},\dots,v_{j_{t_1}},v'_1,\dots,v'_{t_2}$ form a basis of $\mathfrak g$. Define the modified linear map by $v_{i,j_\ell}\mapsto v_{j_\ell}$ and $v'_{i,t}\mapsto v'_t$. The corresponding $\tilde{\varphi}_i:\tilde{N}_i \to \tilde{G}_0$ satisfies the lemma. 
\end{proof}

The preceding lemma shows that $D_i$ and $D_i'$ agree on each fixed ball for all sufficiently large $i$. We now prove that $D_i=D_i'$ for all sufficiently large $i$. The issue is to rule out additional relations outside the ball on which agreement is already known. We already know that $G_i(p_i,R)$ defines $G_i$. In the case that $G_i/\Gamma_i = G/G_0$ is finite, we can show $D_i=D_i'$ by a similar argument in \cite[Lemma 5.5]{Wang2026}. 

In the general case, $G/G_0$ is finitely presented. If $D_i \varsubsetneq D_i'$, the extra relation in $D_i'$ can be represented by local relations in $G_i(p_i,R)$. Then we use the polynomial property of BCH formula for simply connected nilpotent Lie group to prove that such extra relation cannot exist for large $i$; see Lemma \ref{lemma:theta_i}.

Set $N_i=\tilde N_i/D_i$ and $\hat\Gamma_i=\tilde\Gamma_i/D_i$. Then $\hat\Gamma_i$ is a discrete subgroup of $N_i$. By Lemma $\ref{lemma:D_i}$, $\tilde\varphi_i$ descends to a diffeomorphism $\varphi_i:N_i\to G_0$. Under this identification, the quotient metrics converge in $C^\infty$ on compact sets to the fixed metric on $G_0$. Let $T_i$ be the maximal torus of $N_i$. Then $\varphi_i(T_i)=T$, and $\varphi_i(gh)=\varphi_i(g)\varphi_i(h)$ for every $g\in N_i$ and $h\in T_i$.

Let $Q:=G/G_0=G_i/\Gamma_i$. By Lemma \ref{lemma:defining_quotient}, $Q$ is finitely presented. Fix a finite presentation 
\[
Q=\langle s_1,\dots,s_J | R_1,\dots, R_K \rangle.
\]
For each $1 \le j \le J$, fix a representative $g_j \in G$ for $s_j \in G/G_0$. For large $i$, choose $g_{i,j} \in G_i$ close to $g_j$, then $g_{i,j}$ also represent $s_j \in G_i/\Gamma_i$.

Let $\tilde A_j$ be the conjugation by $g_j$ on $\tilde{G}_0$. For all large $i$, the conjugation by $g_{i,j}$ maps a smaller nilprogression to a subset of $P_i$, thus induces a homomorphism $\tilde A_{i,j}$ on $\tilde{N}_i$ which preserves $\tilde{\Gamma}_i$. Applying the same argument to $g_{i,j}^{-1}$ gives the inverse of $\tilde A_{i,j}$. Since the conjugation by $g_{i,j}$ is defined on $\Gamma_i$, $\tilde A_{i,j}$ preserves $D_i'$. Since $g_{i,j}$ is close to $g_j$, $\tilde A_{i,j}$ is close to $\tilde A_j$. In particular, $\tilde A_{i,j}$ preserves $D_i$ as well.

For each $1 \le k \le K$, evaluating $R_k$ at $g_1,\ldots,g_J$ gives an element $y_k\in G_0$. Similarly, evaluating $R_k$ at $g_{i,1},\ldots,g_{i,J}$ gives $y_{i,k}\in\Gamma_i$. We can choose $r>0$ so that each $y_{k} \in B_{r/2}(e_{G_0})$. Then for large $i$ and all $k$,  $y_{i,k} \in B_{r}(e_{\Gamma_i})$

Choose a lift $\tilde y_k$ of $y_k$ and assume $\tilde{y}_k \in B_{r/2}(e_{\tilde{G}_0})$ for each $k$. Then there is a unique lift $\tilde{y}_{i,k} \in \tilde{\Gamma}_i$ of $y_{i,k}$ converging to $\tilde{y}_k$.

Let $F:=F(s_1',\dots,s_J')$ be the free group generated by $\{s_1',\dots,s_J'\}$. Define the natural surjective homomorphism $\pi:F \to Q$ by $\pi(s_j')=s_j$. Construct homomorphisms  $\alpha_i:F \to G_i$ by $\alpha_i(s_j')=g_{i,j}$, $\tilde{\beta}_i: F \to \mathrm{Aut}(\tilde{\Gamma}_i)$ by $\tilde{\beta}_i(s_j')= \tilde{A}_{i,j}$. Similarly define $\alpha:F \to G$ and $\tilde{\beta}:F \to \mathrm{Aut}(\tilde{G}_0)$.  
For any $1 \le k \le K$, replacing $s_j$ by $s_j'$ in the expression of the relation $R_k$, we denote this word as $R_k' \in F$. Then $\alpha_i(R_k')=y_{i,k}$, $\alpha(R_k')=y_k$. For each $w\in F$, the automorphism $\tilde\beta_i(w)$ of $\tilde\Gamma_i$ lifts conjugation by $\alpha_i(w)$ on $\Gamma_i$.

Since $\tilde A_{i,j}$ preserves $D_i$ for each $j$, $\tilde A_{i,j}$ descends to an automorphism $A_{i,j}$ on $N_i$ which is close to $A_{j}$, the conjugation by $g_j$ on $G_0$. Also $\tilde{\beta}_i$ descends to a homomorphism $\beta_i: F \to \mathrm{Aut}(N_i)$. Similarly, $\tilde\beta$ descends to the homomorphism $\beta:F\to\operatorname{Aut}(G_0)$ given by $\beta(w)(h)=\alpha(w)h\alpha(w)^{-1}$.

For all large $i$, by Lemma \ref{lemma:D_i}, $\hat \Gamma_i$ is isomorphic to $\Gamma_i$ on $r$-balls of the identities. Then we may take a unique lift $\hat{y}_{i,k} \in B_r(e_{N_i})$ of $y_{i,k}$. Since $g_{i,j}$ converges to $g_j$, we conclude that $\hat{y}_{i,k}$ converges to $y_k$.
 
Let $F_0=\ker(\pi: F \to Q)$. Then we define $\theta_i:F_0 \to \hat{\Gamma}_i$ by the following. For every $g \in F_0$ with an expression
\[
g=\prod_{l=1}^L g_l(R_{k_l}')^{\delta_l}g_l^{-1},
\]
where $1 \le k_l \le K$, $g_l \in F$ and $\delta_l=\pm 1$, define 
\[
\theta_i(g)= \prod_{l=1}^L \beta_i(g_l)\hat{y}_{i,k_l}^{\delta_l}.
\]
Similarly define $\theta:F_0 \to G_0$ by $\theta(g)=\prod_{l=1}^L \beta(g_l)y_{k_l}^{\delta_l}$.
\begin{lemma}\label{lemma:theta_i}
$\theta$ is a well-defined homomorphism. For all large $i$, $\theta_i$ is a well-defined homomorphism.
\end{lemma} 
\begin{proof}
Concatenation of expressions gives multiplicativity once independence of the chosen expression is established. For any expression of the identity of $F_0$, 
\[
I=\prod_{l=1}^L g_l(R_{k_l}')^{\delta_l}g_l^{-1},
\]
define 
\[
\Theta_{i}^I:=\prod_{l=1}^L \tilde{\beta}_i(g_l)\tilde{y}_{i,k_l}^{\delta_l}, \ 
\Theta^I:=\prod_{l=1}^L \tilde{\beta}(g_l)\tilde{y}_{k_l}^{\delta_l}. 
\]
For an expression $I$ representing the identity, the required conditions are $\Theta^I\in D_\infty$ and $\Theta_i^I\in D_i$.

Since $I$ is the expression of the identity in $F_0$, $\prod_{l=1}^L \beta(g_l)y_{k_l}^{\delta_l} =\alpha(I)=e_{G}$. Thus $\Theta^I \in D_{\infty}$ and $\theta$ is well-defined.
Similarly, since $\alpha_i(I)=e_{\Gamma_i}$, $\Theta_i^I \in D_i'$.
For each fixed expression $I$ of the identity, the preceding lemma gives $\Theta_i^I\in D_i$ for all sufficiently large $i$. We must show that the threshold can be chosen independently of $I$.

We use the basis for $\mathfrak{n}_i$ and $\mathfrak{g}$ constructed in the last paragraph of the proof of Lemma \ref{lemma:D_i}. For simplicity, we use notations $\{v_{i,1},\dots,v_{i,t_1+t_2}\}$ and $\{v_{1},\dots,v_{t_1+t_2}\}$. From now on, we fix them as basis of coordinates on $\mathfrak{n}_i$ and $\mathfrak{g}$. Notice that for any $g \in D_i$, $\mathrm{log}_{\mathfrak{n}_i}(g)=(0,0,...,0,x_1,...,x_{t_2})$, the first $t_1$ coordinates are $0$.

For each expression $I$ of the identity, write 
\[
\mathrm{log}_{\mathfrak{n}_i}(\Theta_i^I)=(f_{i,1}^I,\dots,f_{i,t_1+t_2}^I), \ \mathrm{log}_{\mathfrak{g}}(\Theta^I)=(f_{1}^I,\dots,f_{t_1+t_2}^I).
\]

For $1\le b,c\le t_1+t_2$, define the structure constants by
\[
[v_{i,b},v_{i,c}]
  = \sum_{d=1}^{t_1+t_2} a_{i,b,c,d}v_{i,d}.
\]
Let $S_i\in\mathbb R^m$ collect these structure constants, the matrix entries of $d\tilde A_{i,j}$ and its inverse, and the coordinates of $\log_{\mathfrak n_i}(\tilde y_{i,k})$ for all $1 \le b,c,d \le t_1+t_2$, $1 \le j \le J$ and $1 \le k \le K$. The number $m$ of coordinates of $S_i$ is independent of $i$.

For each $I$ and $t$, the Baker–Campbell–Hausdorff formula gives a polynomial $P_t^I$ on $\mathbb R^m$ such that $f_{i,t}^I=P_t^I(S_i)$. Its coefficients depend only on $I$ and the coefficients of the Baker–Campbell–Hausdorff formula, so the same polynomial works for every $i$. For fixed $I$, we have $\Theta_i^I\in D_i$ for large $i$. Its logarithmic coordinates converge to those of $\Theta^I$ and lie in $\{0\}^{t_1}\times\mathbb Z^{t_2}$, so they eventually agree exactly. Then for sufficiently large $i$, $P^I_t(S_i)-f_t^I=0$ for any $1 \le t \le t_1+t_2$.

Consider the ideal generated by $P_t^I-f_t^I$ for all expressions $I$ of the identity and $1 \le t \le t_1+t_2$. Since the polynomial ring is Noetherian, finitely many of the polynomials $P_t^I-f_t^I$ generate this ideal. Then we conclude that there exists $i_0$ so that if $i \ge i_0$, $P^I_t(S_i)-f_t^I=0$ for all expressions $I$ of the identity and any $1 \le t \le t_1+t_2$. Thus, for every $i\ge i_0$, $\Theta_{i}^I \in D_i$ and $\theta_i$ is well-defined. 
\end{proof}

By the definition of $\theta_i$, for any $g_0 \in F_0$ and $g \in F$,
\begin{equation}
\theta_i(gg_0g^{-1})=\beta_i(g)(\theta_i(g_0)),
\end{equation}
and the conjugation by $\theta_i(g_0)$ on $N_i$ is exactly $\beta_i(g_0)$.

Define the group $N_i \rtimes F$ by 
\[
(h_1,g_1)(h_2,g_2)=(h_1 \cdot \beta_i(g_1)(h_2),g_1g_2),
\]
where $h_1,h_2 \in N_i$ and $g_1,g_2 \in F$.

Define $E_i$ as the quotient of $N_i\rtimes F$ by the normal subgroup generated by the elements $(\hat y_{i,k}^{-1},R_k')$, $1\le k\le K$. Thus $[h,R_k'g]=[h\hat y_{i,k},g]$ in $E_i$.

We use Lemma~\ref{lemma:theta_i} to identify the kernel of the quotient map $N_i\rtimes F\to E_i$. Let $K_i \le \hat{\Gamma}_i \rtimes F$ be the set $\{(\theta_i(g)^{-1},g) | g \in F_0\}$.
\begin{lemma}\label{lemma:K_i}
The kernel of the quotient map $N_i\rtimes F\to E_i$ is $K_i$.
\end{lemma}
\begin{proof}
Let $H_i=\ker(N_i\rtimes F\to E_i)$. We first show that $K_i$ is a normal subgroup of $N_i\rtimes F$.

For any $g_1,g_2 \in F_0$, 
\[
\begin{aligned}
(\theta_i(g_1)^{-1},g_1)(\theta_i(g_2)^{-1},g_2)
 &= \bigl(\theta_i(g_1)^{-1} \cdot  \beta_i(g_1)(\theta_i(g_2)^{-1}),\,g_1g_2\bigr) \\
 &= \bigl(\theta_i(g_2)^{-1}\theta_i(g_1)^{-1},\,g_1g_2\bigr) \\
 &= \bigl(\theta_i(g_1g_2)^{-1},\,g_1g_2\bigr).
\end{aligned}
\]
Thus $K_i$ is a subgroup. For any $g_0 \in F_0$, $h \in N_i$ and $g \in F$,
\[
(h,e_F)(\theta_i(g_0)^{-1},g_0)(h^{-1},e_F)=(h \theta_i(g_0)^{-1} \cdot \beta_i(g_0)(h^{-1}) ,g_0)=(\theta_i(g_0)^{-1},g_0),
\]  
\[
(e_{N_i},g)(\theta_i(g_0)^{-1},g_0)(e_{N_i},g^{-1})=(\theta_i(gg_0g^{-1})^{-1},gg_0g^{-1}).
\]
Thus $K_i$ is a normal subgroup of $N_i \rtimes F$.

Since $\theta_i(R_k')=\hat y_{i,k}$, the normal subgroup $K_i$ contains every defining relator and hence contains $H_i$. Under the projection $N_i\rtimes F\to F$, the image of $H_i$ is the normal closure of the $R_k'$, namely $F_0$. By definition, this projection maps $K_i$ bijectively onto $F_0$. Therefore $H_i=K_i$.
\end{proof}

\begin{corollary}
The natural homomorphism from $N_i \to E_i$, $h \mapsto [h,e_F]$ is injective. Thus we can identify $N_i$ as a normal subgroup of $E_i$.
\end{corollary}

\begin{theorem}\label{thm:D_i=D_i'}
For all large $i$, $D_i=D_i'$ and there is a natural injective homomorphism $\omega_i:G_i \to E_i$.
\end{theorem}
\begin{proof}
By assumption $G_i(p_i,R)$ defines $G_i$. For fixed $R>0$, the image of $G(p,2R)$ in $Q$ is finite. For any $q \in Q$, we fix a pre-image $\tilde{q} \in F$ of $q$. We assume $\tilde{e}_{Q}=e_F$. Thus there exists $R'>0$ such that for all large $i$, any $g \in G_i(p_i,R)$ can be uniquely expressed by $h\alpha_i(\tilde{q})$ for some $q \in Q$ and $h \in \Gamma_i(p_i,R')$.
 
For large $i$, we can identify $\Gamma_i(p_i,R')$ as a subset of $\hat{\Gamma}_i$. Then we can choose a unique bounded lift $\hat{h} \in \hat{\Gamma}_i$ of $h$. Then we define $\omega_i:G_i(p_i,R) \to E_i$ by $\omega_i(g)=[\hat{h},\tilde{q}]$. We check that $\omega_i$ is a local group homomorphism. Let $g_1,g_2\in G_i(p_i,R)$ satisfy $g_1g_2\in G_i(p_i,R)$. Write
\[
g_1=h_1\alpha_i(\tilde q_1),\qquad
g_2=h_2\alpha_i(\tilde q_2),\qquad
g_1g_2=h_3\alpha_i(\tilde q_3).
\]
Since $q_3=q_1q_2$, we have $\tilde q_1\tilde q_2\tilde q_3^{-1}\in F_0$. Then
\[
\hat h_3=\hat h_1 \cdot \beta_i(\tilde q_1)(\hat h_2) \cdot \theta_i(\tilde q_1\tilde q_2\tilde q_3^{-1}).
\]

Notice that $[\theta_i(\tilde{q}_1\tilde{q_2}\tilde{q}_3^{-1}),\tilde{q}_3\tilde{q}_2^{-1}\tilde{q}_1^{-1}]$ is trivial in $E_i$.
\[
\omega_i(g_1)\omega_i(g_2)
=[\hat h_1 \cdot \beta_i(\tilde q_1)(\hat h_2),\,\tilde q_1\tilde q_2]
=[\hat h_3,\tilde q_3].
\]
Thus we have a local group homomorphism $\omega_i:G_i(p_i,R) \to E_i$.

Since $G_i(p_i,R)$ defines $G_i$, the local homomorphism extends to a homomorphism $\omega_i:G_i\to E_i$. Let $\pi_i:\hat\Gamma_i\to\Gamma_i$ be the quotient map. By the local definition of $\omega_i$, the homomorphisms $h\mapsto\omega_i(\pi_i(h))$ and $h\mapsto[h,e_F]$ agree on the images of the generators $u_{i,t}$. Hence they agree on $\hat\Gamma_i$. Since $N_i\to E_i$ is injective, $\pi_i$ is injective. Thus $D_i=D_i'$, and $\omega_i$ is injective on $\Gamma_i$.

Let $\rho_i:E_i\to Q$ be the projection given by $\rho_i([h,w])=\pi(w)$. By construction, $\rho_i\circ\omega_i$ agrees with the quotient map $G_i\to Q$ on $G_i(p_i,R)$, hence on $G_i$. It follows that $\ker\omega_i \le \Gamma_i$. Since $\omega_i$ is injective on $\Gamma_i$, it is injective on $G_i$.
\end{proof}
Henceforth, take $i$ sufficiently large that $D_i=D_i'$. We identify $\hat\Gamma_i$ with $\Gamma_i$ and regard $G_i$ as a subgroup of $E_i$.

\subsection{\texorpdfstring{Extension of the $N_i$-action to $E_i$}{Extension of the Ni-action to Ei}}
By the global slice theorem, the $G_0$-action on $Y$ admits a global $T$-slice $S$. We henceforth identify $Y$ with $G_0\times_T S$, with $G_0$ acting by left translation on the first factor. Identify $T_i$ with $T$ via $\varphi_i$. We define $Y_i=N_i\times_{T_i}S$. 

The identity $\varphi_i(gh)=\varphi_i(g)\varphi_i(h)$ for $h\in T_i$ shows that $\varphi_i\times\mathrm{id}_S$ descends to the homeomorphism $J_i([g,x])=[\varphi_i(g),x]$. Let $p_i'=J_i^{-1}(p)$.

The group $N_i$ acts on $Y_i$ by left translation on the first factor. We now extend this action to $E_i$. Write $\bar G_0=G_0/T$, $\bar N_i=N_i/T_i$ and $\bar{S}=S/T=S/T_i$.
%\[
%Y/T \cong \bar{G}_0 \times \bar{S}, \ Y_i/T_i \cong \bar{N}_i \times \bar{S}, \ \bar{S}:=S/T.
%\]

For any $q \in Q$, we fix a pre-image $\tilde{q} \in F$ of $q$. We assume $\tilde{e}_{Q}=e_F$. Define $r:Q \to G$ and $r_i:Q \to G_i$ by $r(q)=\alpha(\tilde{q})$ and $r_i(q)=\alpha_i(\tilde{q})$. Then for any fixed $q \in Q$, $r_i(q)$ converges to $r(q)$. %Let $\bar{r}(q) \in \bar{G}:=G/T$ and $\bar{r}_i(q) \in \bar{E}_i=E_i/T_i$ be their quotient images. 

For any $q \in Q$, to define $r_i(q)$-action on $Y_i$, we shall express $r(q)$-action on $Y=G_0 \times_{T} S$. 

For any $q_1,q_2 \in Q$, define
\[
\eta(q_1,q_2)=\tilde{q}_1\tilde{q}_2\widetilde{q_1q_2}^{-1} \in F_0.
\]
Then define
\[
\tau_i(q_1,q_2)=\alpha_i(\eta(q_1,q_2))=r_i(q_1)r_i(q_2)r_i(q_1q_2)^{-1} \in \Gamma_i \le E_i,
\]
\[
\tau(q_1,q_2)=\alpha(\eta(q_1,q_2))=r(q_1)r(q_2)r(q_1q_2)^{-1} \in G_0.
\]
Then for fixed $q_1,q_2 \in Q$, $\tau_i(q_1,q_2) \to \tau(q_1,q_2)$. 

For any $g \in G$, let $C(g)$ be the conjugation by $g$ on $G$. Then 
\begin{equation}\label{eq:conj}
C(\tau(q_1,q_2))\beta(\widetilde{q_1q_2})=\beta(\tilde{q}_1) \beta(\tilde{q}_2) 
\end{equation}

For any $g \in G_0$ and $x \in S$, let $\bar{g}$ and $\bar{x}$ be their quotient images in $\bar{G}_0$ and $\bar{S}$. For any $q \in Q$ and $x \in S$, assume $r(q)([e_{G_0},x])=[g,y]$. Define $v_q(\bar{x})=\bar{g} \in \bar{G}_0$; notice $v_q:\bar{S} \to \bar{G}_0$ is well-defined. Choose a linear complement $V$ to $\operatorname{Lie}(T)$ in $\mathfrak g$. In exponential coordinates, the inverse of the projection $V\to\mathfrak g/\operatorname{Lie}(T)$ defines a smooth section $L:\bar{G}_0\to G_0$.

Set $b(q,\bar x)=L(v_q(\bar x))$. There is a unique $\sigma_q(x)\in S$ such that $r(q)[e_{G_0},x]=[b(q,\bar x),\sigma_q(x)]$.  Then for any $g \in G_0$, 
\begin{equation}\label{e1}
r(q)([g,x])=[\beta(\tilde{q})(g) \cdot b(q,\bar{x}),\sigma_q(x)].
\end{equation}

\begin{lemma}
For any $q \in Q$, $\sigma_q:S \to S$ is a homeomorphism.
\end{lemma}
\begin{proof}
For any $t \in T$, by \eqref{e1}, $\sigma_q(tx)=\beta(\tilde{q})(t)\sigma_q(x)$. $r(q)$ is a homeomorphism and $r(q)r(q^{-1})=\tau(q,q^{-1}) \in G_0$. 
By \eqref{e1}, 
\[
r(q)r(q^{-1})([e_{G_0},x])=[\beta(\tilde{q})(b(q^{-1},\bar{x})) \cdot b(q,q^{-1}\bar{x}),\sigma_q \sigma_{q^{-1}}(x)].
\]
Since $r(q)r(q^{-1})([e_{G_0},x])=[\tau(q,q^{-1}),x]$, there exists a continuous map $s:S/T \to T$ so that $
\sigma_q \sigma_{q^{-1}}(x)=s(\bar{x})x$. Thus $\sigma_q\circ\sigma_{q^{-1}}$ is a homeomorphism. Interchanging $q$ and $q^{-1}$ gives the same conclusion for the reverse composition. Hence $\sigma_q$ is a homeomorphism.
\end{proof}

Notice that the quotient action induced by $\sigma_q$ on $S/T=Y/G_0$ is the action of $q$.

Let $v_{i,q}=\bar{\varphi}_i^{-1} \circ v_q$ where $\bar{\varphi}_i:\bar{N}_i \to \bar{G}_0$ is the quotient of $\varphi_i$. Using the linear map on Lie algebra when defining $\varphi_i$, we can pull back $V$ to a linear subspace $V_i$ of $\mathfrak{n}_i$. Then we use $V_i$ to construct a smooth section map $L_i:\bar{N}_i \to N_i$. Then $L_i$ converges to $L$. Define $b_i:Q \times \bar{S} \to N_i$ by $b_i(q,\bar{x})=L_i(v_{i,q}(\bar{x}))$. 

The formula \eqref{e1} for the $G$-action on $Y$ suggests the following candidate for the action of $hr_i(q)$ at $[g,x] \in Y_i$,
\begin{equation}\label{e2}
[h \cdot \beta_i(\tilde{q})(g) \cdot b_i(q,\bar{x}),\sigma_q(x)].
\end{equation} 
Under the identification $T_i\cong T$, for any $\tilde{q} \in F$, $\beta(\tilde q)$ coincides with $\beta_i(\tilde q)$ on $T_i=T$. Since $T_i$ is central in $N_i$ and $\sigma_q(tx)=\beta(\tilde q)(t)\sigma_q(x)$, formula $\eqref{e2}$ assigns the same class to $(gt,x)$ and $(g,tx)$. It therefore defines a map on $Y_i$.

To obtain an $E_i$-action, these maps must respect the relation
\[
r_i(q_1)r_i(q_2)=\tau_i(q_1,q_2)r_i(q_1q_2).
\]
We compare the two sides on a point $[g,x]\in Y_i$ and seek a correction $u_i:Q\times\bar S\to N_i$ for which this relation holds using the definition
\begin{equation}\label{e3}
hr_i(q)([g,x])=[h \cdot \beta_i(\tilde{q})(g) \cdot u_i(q,\bar{x}) \cdot  b_i(q,\bar{x}),\sigma_q(x)].
\end{equation} 

We want to use \eqref{e2} to define $hr_i(q)$-action on $Y_i$ and study the error compared with \eqref{e1}. Recall that $\tau(q_1,q_2)r(q_1q_2)=r(q_1)r(q_2)$. Use \eqref{e1},
\begin{equation}\label{eq:e1}
\tau(q_1,q_2)r(q_1q_2)([g,x])=[C(\tau(q_1,q_2))\beta(\widetilde{q_1q_2})(g) \cdot \tau(q_1,q_2) \cdot b(q_1q_2,\bar{x}),\sigma_{q_1q_2}(x)]
\end{equation}
\begin{equation}\label{eq:e2}
r(q_1)r(q_2)([g,x])= [\beta(\tilde{q}_1)\beta(\tilde{q}_2)(g) \cdot \beta(\tilde{q}_1)(b(q_2,\bar{x})) \cdot b(q_1,q_2\bar{x}), \sigma_{q_1} \circ \sigma_{q_2}(x)].
\end{equation}
Let $a_1$ and $a_2$ denote the first coordinates in $\eqref{eq:e1}$ and $\eqref{eq:e2}$, respectively. Let $\Delta(q_1,q_2,\bar x)=a_2^{-1}a_1$. By \eqref{eq:conj}, we have 
\[
\Delta(q_1,q_2,\bar{x})=(b(q_1,q_2\bar{x}))^{-1}  \cdot \beta(\tilde{q}_1)(b(q_2,\bar{x})^{-1}) \cdot \tau(q_1,q_2) \cdot b(q_1q_2,\bar{x}).
\]
Then $\Delta(q_1,q_2,\bar{x}) \in T$ and $\Delta(q_1,q_2,\bar{x}) \sigma_{q_1q_2}(x)= \sigma_{q_1} \sigma_{q_2}(x)$. 

Applying the same comparison to the candidate maps in $\eqref{e2}$ gives
\[
\Delta_i(q_1,q_2,\bar{x})=(b_i(q_1,q_2\bar{x}))^{-1} \cdot \beta_i(\tilde{q}_1)(b_i(q_2,\bar{x})^{-1}) \cdot \tau_i(q_1,q_2) \cdot b_i(q_1q_2,\bar{x}).
\]
Notice $\Delta(q_1,q_2,\bar{x}) \sigma_{q_1q_2}(x)=\sigma_{q_1}\sigma_{q_2}(x)$. $\tau_i(q_1,q_2)r_i(q_1q_2)$-action coincides with $r_i(q_1)r_i(q_2)$-action if $\Delta_i(q_1,q_2,\bar{x})=\Delta(q_1,q_2,\bar{x})$ for all $\bar{x} \in \bar{S}$.  

$\Delta(q_1,q_2,\bar{x}) \in T = T_i$. For fixed $q_1,q_2$ and $\bar{x}$, $\Delta_i(q_1,q_2,\bar{x}) \to \Delta(q_1,q_2,\bar{x})$ as $i \to \infty$. The difference between $\Delta_i$ and $\Delta$ is the error we need to fix. 

We shall follow the strategy of \cite[Lemma 3.1.2]{Dekimpe}. We first treat the abelian case and write the group law additively. The argument follows the averaging proof that $H^2(F',\mathbb{R}^n)=0$ for a finite group $F'$. Two features of our setting require care. Since $N_i$ need not be simply connected, we lift the error to $\tilde N_i$ before averaging. Since $Q$ may be infinite, we use a cutoff function on $\bar S$ to form the average.

Since $N_i$ and $G_0$ are abelian, we can identify $\tilde{N}_i$ and $\tilde{G}_0$ by $\tilde{\varphi}_i$. Moreover, $\beta_i$ and $\beta$ are trivial on $F_0=\ker(F\to Q)$. They therefore induce actions of $Q$.

Define the error $C_i(q_1,q_2,\bar{x}):=\Delta_i(q_1,q_2,\bar{x})-\Delta(q_1,q_2,\bar{x}) \in N_i$. Define the coboundary operator 
\begin{equation}\label{def:delta}
\begin{aligned}
\delta C_i(q_1,q_2,q_3,\bar{x})
  &= \beta_i(q_1)C_i(q_2,q_3,\bar{x})
     + C_i(q_1,q_2q_3,\bar{x}) \\
  &\quad {}- C_i(q_1,q_2,q_3\bar{x})
           - C_i(q_1q_2,q_3,\bar{x}).
\end{aligned}
\end{equation}
\begin{lemma}\label{lemma:vanish}
$\delta C_i$ vanishes for all large $i$.
\end{lemma}
\begin{proof}

We have two ways to compute $r_i(q_1)r_i(q_2)r_i(q_3) \in G_i$. Grouping the last two factors gives
\[
r_i(q_1)\tau_i(q_2,q_3)r_i(q_2q_3)=\beta_i(q_1)(\tau_i(q_2,q_3)) \tau_i(q_1,q_2q_3) r_i(q_1q_2q_3).
\]
Grouping the first two factors gives
\[
\tau_i(q_1,q_2)r_i(q_1q_2)r_i(q_3)=\tau_i(q_1,q_2) \tau_i(q_1q_2,q_3)r_i(q_1q_2q_3).
\]
Therefore 
\begin{equation}\label{eq:equal}
\beta_i(q_1)(\tau_i(q_2,q_3)) + \tau_i(q_1,q_2q_3) = \tau_i(q_1,q_2) + \tau_i(q_1q_2,q_3). 
\end{equation}

Now we use \eqref{e2} for the candidate map associated to $r_i(q)$. Then for any $q_1,q_2 \in Q$, $r_i(q_1)r_i(q_2)$-action at $[g,x]$ is equal to $(\tau_i(q_1,q_2)-C_i(q_1,q_2,\bar{x}))r_i(q_1q_2)$-action at $[g,x]$.

We compute $r_i(q_1)r_i(q_2)r_i(q_3)$-action in two ways. Grouping the last two maps gives
\[
(\beta_i(q_1)(\tau_i(q_2,q_3)-C_i(q_2,q_3,\bar{x}))+\tau_i(q_1,q_2q_3)-C_i(q_1,q_2q_3,\bar{x}))r_i(q_1q_2q_3).
\]
Grouping the first two maps gives
\[
(\tau_i(q_1,q_2) -C_i(q_1,q_2,q_3\bar{x}) + \tau_i(q_1q_2,q_3)-C_i(q_1q_2,q_3,\bar{x}))r_i(q_1q_2q_3).
\]
Comparing the two expressions and cancelling the $\tau_i$-terms
using \eqref{eq:equal}, we obtain $\delta C_i(q_1,q_2,q_3,\bar x) \in T_{\sigma_{q_1q_2q_3}(x)}$ where $x$ is a pre-image of $\bar{x}\in\bar{S}$. 

Notice that $T$-action is free on an open dense subset of $S$ and $\delta C_i(q_1,q_2,q_3,\bar x)$ is continuous with respect to $\bar{x}$. Thus $\delta C_i$ vanishes.
\end{proof}

Since we shall fix the error by an averaging argument, we need to lift $C_i$ to the simply connected nilpotent Lie group $\tilde{N}_i$. By the Lie algebra identification, we can lift $L:\bar{G}_0 \to G_0$ and $L_i:\bar{N}_i \to N_i$ to $\tilde{L}:\bar{G}_0 \to \tilde{G}_0$ and $\tilde{L}_i:\bar{N}_i \to \tilde{N}_i$. Then define $\tilde{b}_i(q,\bar{x})=\tilde{L}_i(v_{i,q}(\bar{x}))$ and $\tilde{b}(q,\bar{x})=\tilde{L}(v_{q}(\bar{x}))$.

For each pair $q_1,q_2\in Q$, fix an expression for
$\eta(q_1,q_2)\in F_0$ as a product of conjugates of relators
and their inverses:
\[
\eta(q_1,q_2)
  = \prod_{l=1}^{L} g_l (R_{k_l}')^{\delta_l} g_l^{-1},
  \qquad \delta_l\in\{-1,1\}.
\]
Using this expression, define
\[
\tilde{\tau}_i(q_1,q_2): = \sum_{l=1}^L \tilde{\beta}_i(g_l)(\tilde{y}_{i,k_l}^{\delta_l}),
\]
\[
\tilde{\tau}(q_1,q_2): = \sum_{l=1}^L \tilde{\beta}(g_l)(\tilde{y}_{k_l}^{\delta_l}).
\]
Then for any fixed $q_1,q_2$, $\tilde{\tau}_i(q_1,q_2) \to \tilde{\tau}(q_1,q_2)$ as $i \to \infty$. By our construction, $\tilde{\tau}_i(q_1,q_2)$ and $\tilde{\tau}(q_1,q_2)$ are lifts of $\tau_i(q_1,q_2)$ and $\tau(q_1,q_2)$ respectively.

For any $q_1,q_2 \in Q$ and $\bar{x}$, define
\[
\tilde{\Delta}(q_1,q_2,\bar{x})=- \tilde{\beta}(\tilde{q}_1)(\tilde{b}(q_2,\bar{x}))- \tilde{b}(q_1,q_2\bar x) +\tilde{\tau}(q_1,q_2)+\tilde{b}(q_1q_2,\bar{x})  ,
\]
\[
\tilde{\Delta}_i(q_1,q_2,\bar{x})=- \tilde{\beta}_i(\tilde{q}_1)(\tilde{b}_i(q_2,\bar{x})) - \tilde{b}_i(q_1,q_2\bar x) + \tilde{\tau}_i(q_1,q_2)+\tilde{b}_i(q_1q_2,\bar{x})  .
\]
By construction, $\tilde\Delta$ and $\tilde\Delta_i$ lift
$\Delta$ and $\Delta_i$, respectively.

Define $\tilde{C}_i=\tilde{\Delta}_i - \tilde{\Delta}$, then $\tilde{C}_i$ is a lift of $C_i$. We can similarly define coboundary $\delta \tilde{C}_i$. Since $\delta C_i$ vanishes, $\delta \tilde{C}_i \in D_i$. For each fixed triple, this is a continuous $D_i$-valued function on the connected space $\bar S=Y/G_0$, hence is constant. 
\begin{lemma}\label{lemma:same}
There exists $i_0$ such that for all $i \ge i_0$, $\delta \tilde{C}_i$ vanishes.
\end{lemma} 
\begin{proof}
We identify $D_i$ and $D_{\infty}$ by $\tilde{\varphi}_i$. By construction, for any fixed $q_1,q_2 \in Q$ and $\bar{x} \in \bar{S}$, $\tilde{\Delta}_i(q_1,q_2,\bar{x}) \to \tilde{\Delta}(q_1,q_2,\bar{x})$. By the definition of coboundary operator, for any fixed $q_1,q_2,q_3 \in Q$, $\delta \tilde{C}_i(q_1,q_2,q_3) \to 0$. $\delta \tilde{C}_i(q_1,q_2,q_3) \in D_i$ and the subgroups $D_i$ are uniformly discrete. We conclude that $\delta \tilde{C}_i(q_1,q_2,q_3)$ vanishes for large $i$ depending on the choice of $q_1,q_2,q_3$. 

Recall for each $q \in Q$, we have a fixed lifting $\tilde{q} \in F$. We define $\tilde{\alpha}(\tilde{q})$-action on $\tilde{G}_0 \times S$ by
\[
\tilde{\alpha}(\tilde{q})(g,x)=(\tilde{\beta}(\tilde{q})(g) + \tilde{b}(q,\bar{x}),\sigma_q(x)).
\]
For every $(g,x)\in\tilde G_0\times S$, the first coordinate of $\tilde\alpha(\tilde q_1)\tilde\alpha(\tilde q_2)(g,x)$ equals that of $\tilde\alpha(\widetilde{q_1q_2})(g,x)$ plus $\tilde\tau(q_1,q_2)-\tilde\Delta(q_1,q_2,\bar x)$.

Apply the proof in Lemma \ref{lemma:vanish} to the $\tilde{\alpha}(\tilde{q}_1)\tilde{\alpha}(\tilde{q}_2)\tilde{\alpha}(\tilde{q}_3)$-action. Then we conclude that 
\[
\delta \tilde{\Delta}(q_1,q_2,q_3,\bar{x}) = \tilde{\beta}(\tilde{q}_1)(\tilde{\tau}(q_2,q_3)) + \tilde{\tau}(q_1,q_2q_3) - \tilde{\tau}(q_1,q_2) - \tilde{\tau}(q_1q_2,q_3). 
\]
Similarly 
\[
\delta \tilde{\Delta}_i(q_1,q_2,q_3,\bar{x}) = \tilde{\beta}_i(\tilde{q}_1)(\tilde{\tau}_i(q_2,q_3)) + \tilde{\tau}_i(q_1,q_2q_3) - \tilde{\tau}_i(q_1,q_2) - \tilde{\tau}_i(q_1q_2,q_3). 
\]
Therefore $\delta \tilde{C}_i(q_1,q_2,q_3)$ can be presented by some polynomials as in the proof of Lemma \ref{lemma:theta_i}. In particular, there exists $i_0$ such that for all $i \ge i_0$, $\delta \tilde{C}_i$ vanishes for all triples.
\end{proof}

\begin{proof}[Proof of Theorem \ref{thm:main}]
We first treat the abelian case. Choose a compactly supported continuous cutoff function $\chi$ on $\bar S$ such that for any $\bar{x} \in \bar{S}$,
\[
\sum_{q \in Q}\chi(q\bar{x})=1.
\]

Notice that $\tilde{\beta}_i(q)$-action on $\tilde{T}_i$ coincides with $\tilde{\beta}(q)$-action on $\tilde{T}$.
For any $q' \in Q$, define 
\[
\tilde{u}_i(q',\bar{x})=\sum_{q \in Q}\chi(q\bar{x})\tilde{C}_i(q',q^{-1},q\bar{x})
\]
and let $u_i(q',\bar x)$ be its image in $N_i$.

For $h\in N_i$ and $q\in Q$, define the map associated to $hr_i(q)\in E_i$ by
\begin{equation}\label{e4}
hr_i(q)([g,x])=[h+\beta_i(\tilde{q})(g)+u_i(q,\bar{x})+b_i(q,\bar{x}),\sigma_q(x)].
\end{equation}

To show that $E_i$-actions are well-defined, we only need to check $r_i(q_1)r_i(q_2)$-action is the same as 
$\tau_i(q_1,q_2)r_i(q_1q_2)$-action.
By \eqref{e4}, the image of $[g,x]$ under $r_i(q_1)r_i(q_2)$ is
\[
\begin{aligned}
\bigl[\, &u_i(q_1,q_2\bar x)
 + \beta_i(\tilde q_1)\bigl(u_i(q_2,\bar x)\bigr)
 + \beta_i(\tilde q_1)\beta_i(\tilde q_2)(g) \\
 &{}+ \beta_i(\tilde q_1)\bigl(b_i(q_2,\bar x)\bigr)
 + b_i(q_1,q_2\bar x),\,
 (\sigma_{q_1}\circ\sigma_{q_2})(x)\,\bigr].
\end{aligned}
\]
The image of $[g,x]$ under $\tau_i(q_1,q_2)r_i(q_1q_2)$ is
\[
[\tau_i(q_1,q_2)+u_i(q_1q_2,\bar{x})+\beta_i(\widetilde{q_1q_2})(g)+b_i(q_1q_2,\bar{x}),\sigma_{q_1q_2}(x)].
\]
Subtracting the first coordinate in the first display from that in the second gives
\begin{equation}\label{e5}
u_i(q_1q_2,\bar{x}) - u_i(q_1,q_2\bar{x}) - \beta_i(\tilde{q}_1)(u_i(q_2,\bar{x}))+\Delta_i(q_1,q_2,\bar{x}) 
\end{equation}

Apply the cocycle identity $\delta\tilde C_i=0$ at $(q_1,q_2,q^{-1},q\bar x)$, multiply by $\chi(q\bar x)$, and sum over $q\in Q$. Reindexing the sum for $\tilde u_i(q_1,q_2\bar x)$ and using $\sum_q\chi(q\bar x)=1$, we obtain
\[
\tilde\beta_i(\tilde q_1)\bigl(\tilde u_i(q_2,\bar x)\bigr)
+\tilde u_i(q_1,q_2\bar x)
-\tilde u_i(q_1q_2,\bar x)
=\tilde C_i(q_1,q_2,\bar x).
\]
Projecting to $N_i$, we see that the error in $\eqref{e5}$ is $\Delta_i-C_i=\Delta$. Since $\sigma_{q_1} \circ \sigma_{q_2} (x) = \Delta(q_1,q_2,\bar{x}) \sigma_{q_1q_2}(x)$, we conclude that $r_i(q_1)r_i(q_2)$-action is the same as 
$\tau_i(q_1,q_2)r_i(q_1q_2)$-action. Thus these maps define an $E_i$-action on $Y_i$. Restricting to $G_i\le E_i$ gives the desired $G_i$-action.

We extend $\varphi_i:N_i \to G_0$ to $\varphi_i:E_i \to G$ by $\varphi_i(hr_i(q))=\varphi_i(h)r(q)$ for any $h\in N_i$ and $q \in Q$. Fix $R_0 > 0$ and let $S'$ be the image of $\overline B_{R_0}(p)$ in $\bar S$. By properness of the $Q$-action, only finitely many $q\in Q$ satisfy $qS' \cap\operatorname{supp}\chi\ne\varnothing$. For each such $q$, the estimate for $\tilde C_i(q',q^{-1},\cdot)$ applies uniformly on the compact set $qS'$, after enlarging the radius if necessary. Thus $\tilde u_i(q',\cdot)\to0$ uniformly on $S'$. This convergence is uniform over the finitely many $q'$ occurring in the fixed displacement ball. Thus on large balls of basepoints, 
\[
(J_i, \varphi_i,\varphi_i^{-1}):(Y_i,p_i',E_i) \to (Y,p,G),
\]
is an $\epsilon_i$-eGHA.

By the construction in the proof of Lemma \ref{lemma:homo} and the choice of the representatives $r_i(q)$, the maps $\varphi_i|_{G_i}$ and $\phi_i$ are $\epsilon_i$-close on each fixed displacement ball $G_i(p_i,R_0)$. Thus 
\[
(J_i^{-1} \circ f_i, \mathrm{Id}, \mathrm{Id}):(X_i,p_i,G_i) \to (Y_i,p_i',G_i) 
\] 
is an $\epsilon_i$-eGHA.

In the general case where $\Gamma_i$ and $N_i$ are nilpotent, we now proceed by induction on the nilpotency class of $N_i$. The abelian case provides the base step. Assume the correction in \eqref{e3} exists when the nilpotency class is at most $L-1$. Assume $N_i$ has nilpotency class $L$. Let $Z_i$ be the center of $N_i$. Then $Z_i$ is normal in $E_i$. Assume $Z_{i}$ converges to $Z \le G_0$ by $\varphi_i$, then $Z$ is in the center of $G_0$ and normal in $G$. 

Consider $N_i/Z_{i} \to G_0/Z$ and $G/Z$-action on $Y/Z$. Then we use the induction assumption to $E_i/Z_i$ and the correction $\bar{u}_i(q,\bar{x}) \in N_i/Z_{i}$ exists. Taking a lifting linear map from the Lie algebra of $N_i/Z_{i}$ to a subspace of the same dimension in the Lie algebra of $N_i$, we can lift $\bar{u}_i$ to $u_i (q,\bar{x}) \in N_i$. Moreover, for any fixed $q \in Q$ and $\bar{x} \in \bar{S}$, $\bar{u}_i(q,\bar{x})$ and $u_i(q,\bar{x})$ are $\epsilon_i$-close to identities for large $i$. 

Lifting the correction from $N_i/Z_i$ to $N_i$ leaves errors with values in $Z_i$. If we try to define $r_i(q)$-action by
\begin{equation}\label{eq:new}
r_i(q)([g,x])=[\beta_i(\tilde{q})(g) \cdot u_i(q,\bar{x}) \cdot b_i(q,\bar{x}),\sigma_q(x)],
\end{equation}
we can similarly define the error $\Delta_i'(q_1,q_2,\bar{x})$. Then $\Delta_i'(q_1,q_2,\bar{x}) - \Delta(q_1,q_2,\bar{x}) \in Z_{i}$ by assumption. Define $C_i'= \Delta_i' - \Delta$ and we can apply the proof of Lemma \ref{lemma:vanish} to prove $\delta C_i'$ vanishes; notice that $C_i'$ is in the center is enough for the proof. Then by the same construction, we can lift $C_i'$ to $\tilde{C}_i'$ as above and $\delta \tilde{C}_i'$ takes values in $\ker(\pi:\tilde{Z}_{i} \to Z_{i})$, where $\tilde{Z}_{i}$ is the universal cover of $Z_{i}$. 

For any fixed $q_1,q_2,q_3 \in Q$, $\delta \tilde{C}_i'(q_1,q_2,q_3)$ vanishes for large $i$. Applying the proof of Lemma \ref{lemma:same}, we can use that $\Delta_i'$ and $\Delta$ take values in the center and show that 
\[
\delta \tilde{\Delta}_i'(q_1,q_2,q_3,\bar{x}) = \tilde{\beta}_i(\tilde{q}_1)(\tilde{\tau}_i(q_2,q_3)) \cdot \tilde{\tau}_i(q_1,q_2q_3) \cdot \tilde{\tau}_i(q_1q_2,q_3)^{-1} \cdot \tilde{\tau}_i(q_1,q_2)^{-1}.
\]
Then we use the same polynomial argument to show that for large $i \ge i_0$, $\delta \tilde{C}_i'$ vanishes for all triples $q_1,q_2,q_3 \in Q$.

Averaging $\tilde{C}_i'$ against the same cutoff function gives a second correction. Applying it eliminates the error and completes the induction.
\end{proof}
\subsection{\texorpdfstring{Properties of $(Y_i,G_i)$}{Properties of (Yi, Gi)}}
We record some consequences of the construction that will be used in the proofs of Theorems A and B. We use the same notation in Theorem \ref{thm:main}.

We first prove an extension lemma for $(X_i,p_i,G_i)$ and $(Y_i,p_i',G_i)$, using the $\epsilon_i$-eGHA
\[
(J_i^{-1}\circ f_i,\mathrm{Id},\mathrm{Id}):(X_i,p_i,G_i)\longrightarrow(Y_i,p_i',G_i).
\] 
See also \cite[Theorem 1.7]{Wang2023}.
\begin{lemma}\label{lemma:global map}
There exists a map $f_i':X_i\to Y_i$ so that for any $g \in G_i$, $g^{-1} \circ f_i' \circ g$ is $\epsilon_i$-close to $J_i^{-1}\circ f_i$ on $B_{100D}(p_i)$.
\end{lemma} 

\begin{proof}
For any $x \in X_i$, since $\mathrm{diam}(X_i/G_i) \le D$, there exists $h_x \in G_i$ such that $d(h_x x,p_i) < 2D$. Fix a $h_x$ and define $f_i'(x)=h_x^{-1} J_i^{-1} \circ f_i(h_x x)$. If $x \in B_{2D}(p_i)$, we simply take $h_x=e_{G_i}$ and $f_i'(x)=J_i^{-1} \circ f_i(x)$. 

For any $g \in G_i$ and $x \in B_{100D}(p_i)$, choose $h_{gx}$ as above. Then $g^{-1}f_i'(gx) = g^{-1}h_{gx}^{-1} J_i^{-1} \circ f_i(h_{gx}gx)$. Since $x \in B_{100D}(p_i)$ and $h_{gx}gx \in B_{2D}(p_i)$, $h_{gx}g \in G_i(p_i,102D)$. Then $g^{-1}f_i'(gx)$ is $\epsilon_i$-close to $J_i^{-1} \circ f_i(x)$.
\end{proof}

\begin{lemma}\label{lemma:2D}
For large $i$ and any $y \in Y_i$, there exists $g_y \in G_i$ such that $g_y y \in B_{2D}(p_i')$.
\end{lemma}
\begin{proof}
Under $J_i$, the $E_i$-orbits in $Y_i$ correspond to the $G$-orbits in $Y$. Since $\operatorname{diam}(Y/G)\le D$, every class in $Y_i/E_i\cong Y/G$ has a representative in $B_{1.5D}(p_i')$. Therefore for any $y \in Y_i$, there exists $g_y' \in E_i$ such that $g_y'y \in B_{1.5D}(p_i')$. On the other hand, since $G_i$ is $\epsilon_i$-dense in $E_i$, there exists $g_y \in G_i$ such that $g_y(g_y')^{-1}$ is $\epsilon_i$ close to $e_{E_i}$. Then $g_yy= g_y(g_y')^{-1} g_y' y \in   B_{2D}(p_i')$.
\end{proof}

\begin{lemma}\label{cor:inter}
For all sufficiently large $i$, every $g\in G_i$ satisfying $gB_{3D}(p_i')\cap B_{3D}(p_i')\ne\varnothing$ belongs to $G_i(p_i,10D)$.
\end{lemma}
\begin{proof}
Let $S_i:=\{g \in G_i | gB_{3D}(p_i') \cap B_{3D}(p_i') \neq \emptyset\}$ and $\pi:G_i \to G_i/\Gamma_i =Q$ be the projection map. For all sufficiently large $i$, the image $\pi(S_i)$ lies in a fixed finite subset $\{q_1,\ldots,q_J\}\subset Q$. Any $g \in S_i$ can be presented by $h r_i(q_j)$ for some $j$ and $h \in N_i$. Since $r_i(q_j) \to r(q_j)$ for each $j$, they are bounded. Thus there exists a uniform $R'>0$ such that $h \in B_{R'}(e_{N_i})$. For large $i$, the average correction for  $r_i(q_j)$ is also small. Therefore we conclude that any $g \in S_i$ is $\epsilon_i$ close to $\phi_i(g)\in G$. Thus $\phi_i(g)B_{3.1D}(p) \cap B_{3.1D}(p)  \neq \emptyset$. Then $g \in G_i(p_i,10D)$.
\end{proof}

\begin{corollary}\label{cor:inj}
For large $i$ and $f_i'$ in Lemma \ref{lemma:global map}, suppose that there exist $x,y \in X_i$ and $g \in G_i$ such that $gf_i'(x),gf_i'(y) \in B_{10D}(p_i')$. Then $d(x,y) \le 21D$.  
\end{corollary}
\begin{proof}
By Lemma \ref{lemma:global map},  $f_i'(x)=h_x^{-1} J_i^{-1} \circ f_i(h_x x)$ and  $f_i'(y)=h_y^{-1} J_i^{-1} \circ f_i(h_y y)$. Since $gf_i'(x) \in B_{10D}(p_i')$ and $h_xf_i'(x) \in B_{3D}(p_i')$, by the proof of Lemma \ref{cor:inter} $gh_x^{-1} \in G_i(p_i,20D)$. Similarly $gh_y^{-1} \in G_i(p_i,20D)$. Then $gx,gy \in B_{100D}(p_i)$. Since $g \circ f_i' \circ g^{-1}$ is $\epsilon_i$-close to $J_i^{-1}\circ f_i$ on $B_{100D}(p_i)$, we have $d(gx,gy) \le 21D$. Thus $d(x,y) \le 21D$.
\end{proof}

\section{Global topological stability}
We prove Theorem A by constructing a surjection on fundamental groups. For Theorem B, we glue local embeddings to obtain a global homeomorphism.

\subsection{Proof of Theorem A}
Theorem A follows from the following result applied to the universal covers $\widetilde M_i$.
\begin{theorem}\label{thm:A}
Let $(X_i,p_i,d_i,\mathfrak m_i)$ be a sequence of $\mathrm{RCD}(K,N)$ spaces. Let $G_i$ be a discrete subgroup of the group of measure-preserving isometries of $X_i$, and suppose that $\operatorname{diam}(X_i/G_i)\le D$. Assume that 
\[
(X_i,p_i,d_i,\mathfrak{m}_i,G_i) \overset{emGH}\longrightarrow (Y,p,d,\mathfrak{m},G).
\] 
If there is a fixed $R\ge20D$ such that $G_i(p_i,R)$ defines $G_i$ for every $i$, then for all sufficiently large $i$ there is a surjective homomorphism $\lambda_i:\pi_1(X_i,p_i) \to \pi_1(Y,p)$.
\end{theorem}

\begin{proof}
First suppose that the maximal small subgroup $H_i\le G_i$ is trivial for all sufficiently large $i$. By Theorem~$\ref{thm:main}$, the triple $(J_i^{-1}\circ f_i,\mathrm{Id},\mathrm{Id})$ is an $\epsilon_i$-equivariant Gromov–Hausdorff approximation on a large ball about $p_i$. Equip $Y_i$ with the pullback metric under $J_i$, so that $J_i$ identifies $(Y_i,p_i')$ isometrically with $(Y,p)$. Since $Y$ is semi-locally simply connected and $Y/G$ is compact, we may choose $0<r_0<D/100$ such that every loop contained in a ball of radius $10r_0$ in $Y$ is null-homotopic in $Y$. Fix $i$ sufficiently large and let $f_i'$ be the map from Lemma~$\ref{lemma:global map}$.

Let $\gamma:[0,1]\to X_i$ be a loop based at $p_i$. Choose a partition $0=t_0<\cdots<t_L=1$ such that $\operatorname{diam}\gamma([t_l,t_{l+1}])<r_0$ for every $l$, and let $\gamma'(t_l)=f_i'(\gamma(t_l))$. For each $l<L$, choose $g_l\in G_i$ such that $g_l\gamma(t_l)\in B_{2D}(p_i)$. By Lemma~$\ref{lemma:global map}$, the points $g_l\gamma'(t_l)$ and $g_l\gamma'(t_{l+1})$ are at distance less than $2r_0$. Join them by a minimizing geodesic $\sigma_l$, parametrized on $[t_l,t_{l+1}]$, and let $\gamma'|_{[t_l,t_{l+1}]}=g_l^{-1}\circ\sigma_l$. Since $f_i'(p_i)=p_i'$, this gives a loop based at $p_i'$. Let $\lambda_i([\gamma])=[\gamma']$.

We show that the based homotopy class of $\gamma'$ is independent of the choices in its construction. Let $\gamma'_1$ and $\gamma'_2$ be two loops obtained from $\gamma$, and suppose first that the second partition refines the first. On each interval $[t_l,t_{l+1}]$ of the first partition, the two paths have the same endpoints. Translate both paths by the element $g_l$ used for this interval. By the estimates in the proof of Lemma~\ref{lemma:global map}, the translated vertices lie within $r_0+\epsilon_i$ of $g_l\gamma'_1(t_l)$. If $h$ is the translating element for a refined subinterval, then $g_lh^{-1}$ has bounded displacement and acts almost isometrically on the ball containing the corresponding geodesic. Thus both translated paths lie in the same $3r_0$-ball for all sufficiently large $i$. By the choice of $r_0$, the two translated paths are homotopic relative to their common endpoints. Applying $g_l^{-1}$ and joining these homotopies over the partition gives $[\gamma'_1]=[\gamma'_2]$. The conclusion for arbitrary partitions follows by passing to a common refinement.

Now let $\hat\gamma$ be a based loop pointwise $r_0$-close to $\gamma$. Use a common partition $0=t_0<\cdots<t_L=1$ for both constructions, and write $\gamma'_l$ and $\hat\gamma'_l$ for the corresponding restrictions to $[t_l,t_{l+1}]$. For $0<l<L$, the points $g_l\gamma'(t_l)$ and $g_l\hat\gamma'(t_l)$ are at distance less than $2r_0$. Join them by a minimizing geodesic and let $s_l$ be its image under $g_l^{-1}$. Take $s_0$ and $s_L$ to be the constant paths at $p_i'$. For $0\le l<L$, the element $g_l$ maps the boundary loop $\gamma'_l s_{l+1}(\hat\gamma'_l)^{-1}s_l^{-1}$ into a $10r_0$-ball. Each boundary loop is therefore null-homotopic, so $\gamma'$ and $\hat\gamma'$ are homotopic relative to the basepoint.

By uniform continuity, a based homotopy can be subdivided into finitely many stages so that consecutive loops are pointwise $r_0$-close. The preceding argument therefore shows that $\lambda_i$ is well defined.

The construction respects concatenation, so $\lambda_i$ is a homomorphism. To prove surjectivity, let $\gamma'$ be a loop based at $p_i'$. By Lemma \ref{lemma:2D}, we can choose a partition $0=t_0<\cdots<t_L=1$ and $g_l \in G_i$ such that $g_l\gamma'([t_l,t_{l+1}])$ lies in a ball of radius $r_0/4$ contained in $B_{3D}(p_i')$. We may take $g_0=e_{G_i}$ and $g_L=e_{G_i}$. Let $\gamma(t_0)=\gamma(t_L)=p_i$. For $0<l<L$, choose $\gamma(t_l)\in X_i$ so that $g_l\gamma(t_l)$ is close to $g_l\gamma'(t_l)$. By Lemma \ref{cor:inter}, $g_{l+1}g_l^{-1} \in G_i(p_i,10D)$. Thus
\[
d(\gamma(t_l),\gamma(t_{l+1}))< d(g_l\gamma'(t_l),g_l\gamma'(t_{l+1})) +2\epsilon_i <r_0.
\]
Join successive vertices by minimizing geodesics to obtain a based loop $\gamma$. By construction, $\lambda_i([\gamma])=[\gamma']$, proving surjectivity.

We now allow $H_i$ to be nontrivial. Let $\pi:X_i\to X_i/H_i$ be the quotient map and put $\bar p_i=\pi(p_i)$. Since $H_i$ converges to the trivial subgroup, the quotient sequence $(X_i/H_i,\bar p_i,G_i/H_i)$ has the same limit $(Y,p,G)$. The quotient groups have no small subgroups with respect to the induced approximations. The preceding argument therefore gives a surjective homomorphism
\[
\bar\lambda_i:\pi_1(X_i/H_i,\bar p_i)\longrightarrow\pi_1(Y,p).
\]
Set $\lambda_i=\bar\lambda_i\circ\pi_*$.

To prove surjectivity, fix $[\gamma']\in\pi_1(Y,p)$ and choose a loop $\gamma$ based at $\bar p_i$ such that $\bar\lambda_i([\gamma])=[\gamma']$. Lift $\gamma$ to $X_i$ starting at $p_i$; see \cite{PanWang2021}. The lifted path ends at $hp_i$ for some $h\in H_i$. Since $H_i$ is small, $d(hp_i,p_i)\le\epsilon_i$. Append a minimizing geodesic from $hp_i$ to $p_i$ to obtain a loop $\tilde\gamma$, and let $c$ be the projection of this geodesic. Then $\pi\circ\tilde\gamma$ first traverses $\gamma$ and then $c$. Since $c$ lies in an $\epsilon_i$-ball, the construction of $\bar\lambda_i$ gives $\bar\lambda_i([c])=1$ for all sufficiently large $i$. Hence $\lambda_i([\tilde\gamma])=\bar\lambda_i([\gamma])=[\gamma']$, proving surjectivity.
\end{proof}

\subsection{Proof of Theorem B}
Applying the following result to the universal covers $\widetilde M_i$ gives Theorem B.
\begin{theorem}\label{thm:B}
Let $(X_i,p_i)$ be a sequence of $n$-dimensional geodesic $\mathrm{Alex}(-1)$ spaces satisfying $\mathcal H^n(B_1(p_i))\ge v>0$. Suppose that $G_i$ is a discrete subgroup of $\mathrm{Isom}(X_i)$ with $\mathrm{diam}(X_i/G_i) \le D$ for some fixed $D>0$. Assume that 
\[
(X_i,p_i,G_i) \overset{eGH}\longrightarrow (Y,p,G).
\] 
If there exists $R \ge 20D$ such that $G_i(p_i,R)$ defines $G_i$ for all $i$, then for all large $i$, $X_i$ is homeomorphic to $Y$.
\end{theorem}

To glue the local embeddings, we use the following consequence of the deformation results of \cite{Siebenmann1972,Perelman1991} and a compactness argument; see also \cite{Kapovitch2007}.
\begin{lemma}\label{lemma:deformation}
Fix a geodesic $\mathrm{Alex}(-1)$ space $(Y,p)$, constants $D>0$ and $C\ge2$, and a positive integer $J$. There is a function $\Phi$, defined for all sufficiently small $\epsilon>0$, with $\Phi(\epsilon)\to0$ as $\epsilon\to0$, for which the following holds. Let $2D\le R\le4D$, $D/C<r<D$, and $x,y_1,\ldots,y_J\in B_{100D}(p)$. Suppose that
\[
f:B_R(x)\cap\bigcup_{j=1}^J B_R(y_j)\longrightarrow Y
\]
is an open embedding that is $\epsilon$-close to the identity. Then there is a homeomorphism $f':Y\to Y$ with the following properties.
\begin{itemize}
\item $f'$ is $\Phi(\epsilon)$-close to the identity map;
\item $f'=f$ on $B_{R-r}(x) \cap ( \cup_{j=1}^J B_{R-r}(y_j))$;
\item $f'$ is the identity outside $B_{R}(x) \cap ( \cup_{j=1}^J B_{R}(y_j))$.
\end{itemize} 
\end{lemma}

\begin{proof}[Proof of Theorem~\ref{thm:B}]
Fix $i$ sufficiently large, and let $S\subset X_i$ be a maximal $D$-separated set. The balls $B_D(x)$, $x\in S$, cover $X_i$. By volume comparison, $S$ admits a partition into $C$ sets $S_1,\ldots,S_C$, each $10D$-separated, where $C$ is bounded in terms of $n$ and $D$.

For each $x_s\in S$, choose $g\in G_i$ such that $gx_s\in B_{2D}(p_i)$. By local stability, there is an open embedding $f'_s:B_{5D}(gx_s)\to Y_i$ that is $\epsilon_i$-close to  the original GHA $J_i^{-1}\circ f_i$. Let $f_s=g^{-1}\circ f'_s\circ g$. By the proof of Lemma \ref{lemma:global map}, if we choose another $h \in G_i$ so that $hx_s \in B_{3D}(p_i)$, then $h \circ f_s \circ h^{-1}$ on $B_{3D}(hx_s)$ is $\epsilon_i$-close to $J_i^{-1}\circ f_i$.

We now glue these embeddings by induction on $j$. Let $S(j)=\bigcup_{a=1}^j S_a$ and $r_j=4D-jD/C$. At step $j$, we construct $F_j:B_{r_j}(S(j))\to Y_i$ such that, for every $g\in G_i$, the restriction of $g\circ F_j\circ g^{-1}$ to $B_{100D}(p_i)\cap gB_{r_j}(S(j))$ is an open embedding $\epsilon_i$-close to $J_i^{-1}\circ f_i$. For $x_s\in S_1$, let $F_1=f_s$ on $B_{r_1}(x_s)$. These balls are pairwise disjoint, so $F_1$ is well defined. By the proof of Lemma \ref{lemma:global map}, for every $g\in G_i$, the restriction of $g\circ F_1\circ g^{-1}$ to $B_{100D}(p_i)\cap gB_{r_1}(S(1))$ is an open embedding $\epsilon_i$-close to $J_i^{-1}\circ f_i$.

Assume the construction is complete at step $j-1$. We first consider a single $x_{s_0} \in S_j$. Let $x_{s_1},\ldots,x_{s_{C'}}$ be the centers in $S(j-1)$ whose $r_{j-1}$-balls meet $B_{r_{j-1}}(x_{s_0})$. By volume comparison, $C'$ is bounded in terms of $n$ and $D$. Take $g_0$ and $f'_{s_0}$ to be the translating element and embedding already chosen in the construction of $f_{s_0}$.

Let $R_j=r_{j-1}-D/2C=r_j+D/2C$. On $B_{r_{j-1}}(g_0x_{s_0}) \cap (\cup_{b=1}^{C'} B_{r_{j-1}}(g_0x_{s_b}))$, $f_{s_0}'$ and $g_0 \circ F_{j-1} \circ g^{-1}_0$ are $\epsilon_i$ close to the original GHA. 
We define the transition map
\[
f=(g_0\circ F_{j-1}\circ g_0^{-1})\circ(f'_{s_0})^{-1}
\]
on the intersection
\[
B_{R_j}\bigl(f'_{s_0}(g_0x_{s_0})\bigr)
\cap\bigcup_{b=1}^{C'}B_{R_j}\bigl(g_0F_{j-1}(x_{s_b})\bigr).
\]
For sufficiently large $i$, the first ball lies in the image of $f'_{s_0}$. If a point in this ball also belongs to the $b$-th ball in the union, comparison with $J_i^{-1}\circ f_i$ shows that its preimage lies within $R_j+\epsilon_i<r_{j-1}$ of $g_0x_{s_b}$. Thus the transition map is well defined on the displayed intersection.
$f$ is an open embedding and $\epsilon_i$-close to the identity map. 

By Lemma~\ref{lemma:deformation}, there is a homeomorphism $f':Y_i\to Y_i$ that is the identity outside the displayed intersection and agrees with $f$ on the same intersection with $R_j$ replaced by $r_j+D/(4C)$. Moreover, $f'$ is $\epsilon_i$-close to the identity.

Set $F_j=F_{j-1}$ on $B_{r_j}(S(j-1))$. On $B_{r_j}(x_{s_0})$, define $F_j=g^{-1}_0 f' \circ f'_{s_0} \circ g_0$. The two formulas agree on the overlap by the choice of $f'$. Notice that $ f' \circ f'_{s_0}$ is an open embedding on $B_{r_j+D/8C}(g_0x_{s_0})$. If $x\in B_{100D}(p_i)\cap g_0B_{r_j}(S(j-1))$ lies outside $B_{r_j+D/(8C)}(g_0x_{s_0})$, then $g_0F_j(g_0^{-1}x)$ is at distance at least $D/(16C)$ from $(f'\circ f'_{s_0})(B_{r_j+D/(20C)}(g_0x_{s_0}))$. Together with the induction hypothesis, this proves the required embedding and approximation properties for $g=g_0$.

Fix $g\in G_i$. If $gB_{r_j}(x_{s_0})$ is disjoint from $B_{100D}(p_i)$, then on $B_{100D}(p_i)$ the map $g\circ F_j\circ g^{-1}$ is a restriction of $g\circ F_{j-1}\circ g^{-1}$, so the induction hypothesis applies. Otherwise $gg_0^{-1}\in G_i(p_i,200D)$, and the preceding argument applies because $gg_0^{-1}$ has bounded displacement.

Since $S_j$ is $10D$-separated, we may perform the gluing simultaneously at all centers in $S_j$. The number of stages is bounded independently of $i$, so the final error still tends to zero as $i\to\infty$.

Since $r_C=3D$ and the $D$-balls centered in $S$ cover $X_i$, the final map $F=F_C$ is defined on all of $X_i$. For every $g\in G_i$, the restriction of $g\circ F\circ g^{-1}$ to $B_{100D}(p_i)$ is an open embedding $\epsilon_i$-close to $J_i^{-1}\circ f_i$. In particular, $F$ is a local homeomorphism.

We show that $F$ is injective. Suppose $F(x_1)=F(x_2)=y$. Choose $g_1,g_2\in G_i$ with $g_kx_k\in B_{2D}(p_i)$ for $k=1,2$. Then $g_1y,g_2y\in B_{3D}(p_i')$, so Lemma~\ref{cor:inter} gives $g_1g_2^{-1}\in G_i(p_i,10D)$. Hence both $g_1x_1$ and $g_1x_2$ lie in $B_{20D}(p_i)$. Their images under $g_1\circ F\circ g_1^{-1}$ coincide. Injectivity on $B_{100D}(p_i)$ gives $g_1x_1=g_1x_2$, and therefore $x_1=x_2$.

It remains to show that $F(X_i)$ is closed in $Y_i$. Let $(x_j)$ be a sequence in $X_i$ such that $F(x_j)\to y_0$. Choose $g\in G_i$ with $gy_0\in B_{2D}(p_i')$. Then $gF(x_j)\in B_{3D}(p_i')$ for all sufficiently large $j$, and the argument of the preceding paragraph gives $gx_j\in B_{20D}(p_i)$. By properness, a subsequence of $gx_j$ converges to some $x_0$. Along this subsequence, $x_j\to g^{-1}x_0$, so continuity gives $y_0=F(g^{-1}x_0)$.

Since $F$ is a local homeomorphism, $F(X_i)$ is open. It is also nonempty and closed. As $Y_i$ is connected, $F(X_i)=Y_i$. Thus $F$ is a bijective local homeomorphism and hence a homeomorphism.
\end{proof}

\bibliographystyle{plain}
\bibliography{bib}
\end{document}